%% file: midl_main.tex
\documentclass{midl} 

\input{packages}
\input{math}

\usepackage{mwe} 
\jmlrvolume{-- Under Review}
\jmlryear{2027}
\jmlrworkshop{Full Paper -- MIDL 2027 submission}
\editors{Under Review for MIDL 2027}

\title[\warmmethod: Warm-Starting DEQ for MRI Reconstruction]
{\warmmethod: Physics-Informed Warm-Starting of Deep Equilibrium Models for Accelerated MRI Reconstruction}

\midlauthor{
    \Name{Antonin Clerc}
    \Email{antonin.clerc@math.u-bordeaux.fr}\\
    \Name{Baudouin {Denis de Senneville}}
    \Email{baudouin.denisdesenneville@math.u-bordeaux.fr}\\
    \Name{Nicolas Papadakis}
    \Email{nicolas.papadakis@math.u-bordeaux.fr}\\
    \addr Univ. Bordeaux, CNRS, Inria, Bordeaux INP, IMB, UMR 5251,
    F-33400 Talence, France
}

\begin{document}

\maketitle

\begin{abstract}
Magnetic resonance imaging (MRI) is inherently time-consuming, making accelerated acquisition essential for clinical applications. Deep equilibrium models (DEQs) provide a principled framework for inverse problems by learning problem-adapted regularization through an implicit fixed-point formulation, but their equilibrium computation remains computationally expensive.
We propose \warmmethod, a physics-informed warm-start strategy that initializes an inertial DEQ using a pretrained reconstruction network. This initialization accelerates equilibrium computation during both training and inference, while providing a more favorable starting point for optimization in non-convex settings.
Experiments on single-coil and multi-coil MRI show that \warmmethod achieves state-of-the-art reconstruction performance while reducing fixed-point computation by a factor of 3 to 10 compared with competing iterative methods. It also demonstrates improved generalization across acceleration factors and anatomical domains between training and testing.
\end{abstract}


\section{Introduction}

\input{intro}

\paragraph{Outline of the paper}
\sectionref{sec:method} presents \warmmethod, introducing the variational DEQ framework and the proposed RAM-based warm-start strategy.~\sectionref{sec:numerical_exp} reports extensive experiments on single-coil and multi-coil MRI. We demonstrate state-of-the-art reconstruction performance, together with strong robustness to changes in undersampling masks and anatomical domains. Finally,~\sectionref{sec:ccl} concludes the paper and discusses its limitations.

\begin{figure}[htbp]
    \floatconts
    {fig:algo_blocks}
    {\caption{\textbf{Overview of the proposed \warmmethod framework.} A pretrained RAM network, built upon DRUNet and incorporating physics-informed convolutional blocks, provides the initial reconstruction for \method. At each iteration, an inertial block monitors the accumulated inertia and extrapolates the current iterate (\equationref{eq:ideq,eq:restart}). A gradient step then combines the explicit regularization and data-fidelity gradients at the extrapolated point. Iterations continue until the stopping criteria is reached. See \algorithmref{algo:RAMiDEQ} for more details.}}
    {
        \centering
        \includegraphics[width=\textwidth, trim= 0cm 0cm 0.cm 0.2cm, clip]{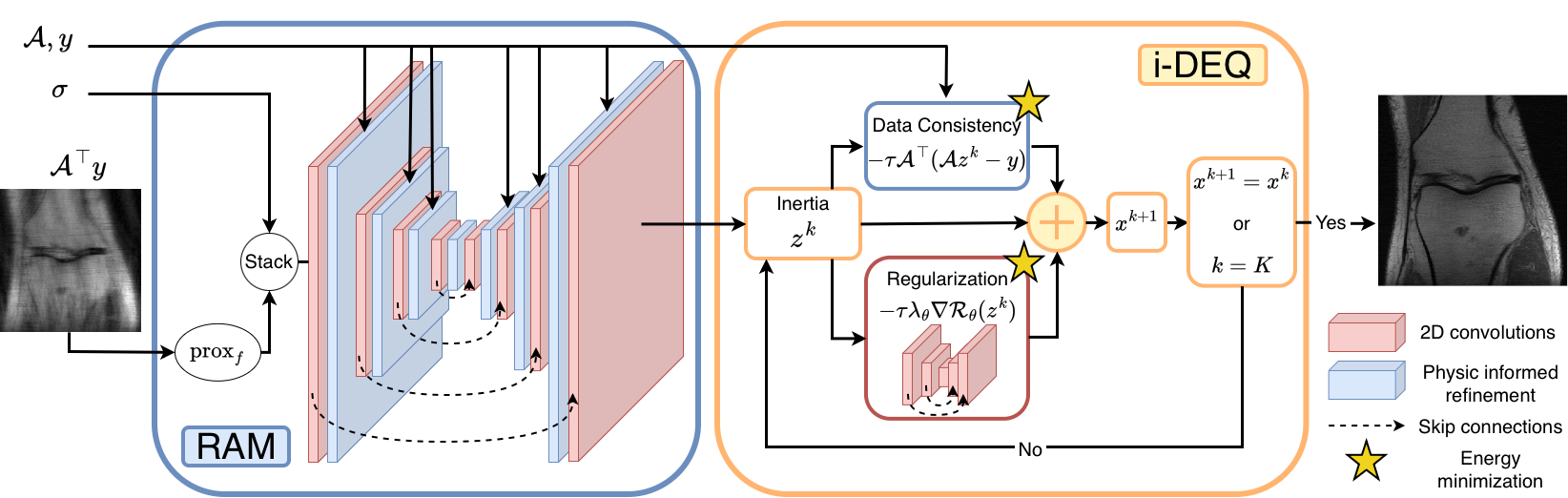}
    }
\end{figure}

\section{Method} \label{sec:method}

Our method extends the implicit optimization framework of \method with a physics-informed warm-start from a pretrained RAM network. We first present the variational DEQ framework, then describe the RAM initialization and its integration into training and inference.

\subsection{Solving the Variational Problem with \method}

Deep Equilibrium (DEQ) models~\citep{bai_multiscale_2020,ghaoui_implicit_2020,Gilton2021DEQImaging} represent networks of infinite effective depth by defining their output $\bar{x}$ as the fixed point of a nonlinear operator $T_\theta:\mathbb{R}^d\rightarrow\mathbb{R}^d$ with shared parameters:
\begin{equation}
\label{eq:fixed-point}
    \bar{x}=T_\theta(\bar{x}).
\end{equation}
This equilibrium is computed approximately through successive applications of the operator until a prescribed stopping criterion is met.
\method~\citep{iDEQ} uses this implicit formulation to solve the variational problem defined in~\equationref{eq:variational_reconstruction}. It relies on an inertial gradient descent scheme~\citep{RISP}, which combines gradient step with momentum to accelerate convergence. The resulting operator \TiDEQ, parameterized by the learnable regularizer $g_\theta$, consists of two successive steps:
\begin{equation}
\label{eq:ideq}
\begin{aligned}
    z^k &= x^k+(1-\alpha)(x^k-x^{k-1}), \qquad &&\textbf{Inertial extrapolation}\\
    x^{k+1} &= z^k-\tau
    \left(
        \nabla f(z^k,y)+
        \lambda\nabla g_\theta(z^k)
    \right), \qquad &&\textbf{Gradient step}
\end{aligned}
\end{equation}
where $\tau$ is the step size and $\alpha\in(0,1]$ controls the contribution of the inertial term. The extrapolation step uses previous updates to build a momentum-based estimate, while the gradient step updates the current iterate by following the gradient of the variational objective.
To prevent excessive momentum and oscillations, \method incorporates an adaptive restart mechanism~\citep{RISP,odono2015adaptive,li2023restarted}. A restart is triggered when
\begin{equation}
\label{eq:restart}
    k\sum_{t=0}^{k-1}
    \|x^{t+1}-x^t\|^2>B^2,
\end{equation}
where $B>0$ is a user-defined restart threshold. When triggered, the inertial term is reset to stabilize the iterations.
The learnable regularizer $g_\theta$ is defined using the GS-Denoiser~\citep{HuraultGSD}, built upon a DRUNet architecture~\citep{DRUNet}, as
\begin{equation}
\label{eq:GSdenoiser}
    g_\theta(x)=\frac{1}{2}
    \left\|x-\mathcal{N}_\theta(x)\right\|^2,
\end{equation}
where $\mathcal{N}_\theta$ denotes the learnable denoising network. To preserve sufficient expressive power, no constraints are imposed on $\mathcal{N}_\theta$ to ensure the convexity of $g_\theta$. Under the assumptions of Proposition~\ref{prop:cv_method}, the resulting nonconvex objective in~\equationref{eq:variational_reconstruction} is guaranteed to converge to a critical point, but not necessarily to a global minimizer.

DEQ models are trained through implicit differentiation of the fixed-point equation~\equationref{eq:fixed-point}, avoiding backpropagation through all iterations of the forward solver~\citep{bai_multiscale_2020}. This makes it possible to train an implicit model without storing the intermediate states of the entire iterative trajectory. The training procedure consists of two steps:
\begin{itemize}[leftmargin=12pt]
    \item[1.] \textbf{Forward pass:} approximate the equilibrium by iteratively applying \TiDEQ.
    \item[2.] \textbf{Backward pass:} for each training sample $(y,x^\star)$, compute the gradients of the MSE loss $\mathcal{L}$ with respect to the model parameters through implicit differentiation, using Jacobian-Free Backpropagation (JFB)~\citep{JFB}.
\end{itemize}

The computational cost of \method remains strongly dependent on the number of iterations required to approximate the equilibrium, particularly during training~\citep{iDEQ}. A natural way to reduce this cost is to improve the initialization of the iterative solver. Warm-start strategies for iterative algorithms have been investigated in previous works~\citep{LoliPiccolomini2025,Desier2026,Rajiv_warm,dudoignon2026accelerating}. However, to the best of our knowledge, using a pretrained network to initialize a DEQ model during both training and inference has not yet been explored. We therefore propose to leverage RAM~\citep{RAM} as a physics-informed warm-start for \method.

\subsection{Warm-Starting \method with RAM}

RAM~\citep{RAM} is a non-iterative, physics-informed neural network designed for general linear inverse problems. Built upon DRUNet~\citep{DRUNet}, it incorporates the acquisition operator $\mathcal{A}$, measurements $y$, and noise statistics directly into its architecture through physics-informed convolutional blocks. In particular, these blocks leverage features involving powers of $\mathcal{A}^\top \mathcal{A}$ to embed acquisition physics into the network's computations. Unlike conventional convolutional neural networks (CNNs) or approaches that enforce data consistency only through the training loss, RAM mimics iterative data-consistency updates within a single forward pass, producing fast and competitive reconstructions~\citep{RAM}. Its physics-informed architecture allows it to account for the acquisition process while retaining the computational efficiency of a single forward pass.
However, despite incorporating acquisition physics, RAM is trained in a E2E fashion and does not explicitly minimize the variational objective in~\equationref{eq:variational_reconstruction}, which \method optimizes through its equilibrium iterations. Nevertheless, its fast inference, high reconstruction quality, and availability of pretrained weights make it a suitable candidate for initializing model-based reconstruction methods. Furthermore, its ability to handle both single-coil and multi-coil MRI makes RAM particularly attractive for providing an initialization across different acquisition configurations without requiring the training of an additional network.

We therefore leverage RAM's reconstruction as a warm-start for \method, retaining its original variational optimization framework while replacing the adjoint-based initialization $\mathcal{A}^\top y$ used in~\citep{iDEQ} with a more informative, physics-informed estimate. Specifically, we define the RAM initialization as
$
    x_{\mathrm{RAM}}
    =
    R_{\theta_{\mathrm{RAM}}}(y,\mathcal{A},\sigma),
$
where $R_{\theta_{\mathrm{RAM}}}$ denotes a pretrained RAM network. The parameters $\theta_{\mathrm{RAM}}$ remain frozen during the training of \warmmethod. We then initialize the equilibrium iterations as
$
    x^0=x^{-1}=x_{\mathrm{RAM}},
$
so that the initial inertial contribution vanishes. Starting from this reconstruction, we iteratively apply the same inertial optimization operator \TiDEQ as in~\equationref{eq:ideq}, refining the RAM prediction while preserving the original variational objective.
The overall architecture and data flow of \warmmethod are illustrated in~\figureref{fig:algo_blocks}, while the training procedure is provided in~\algorithmref{algo:RAMiDEQ} in~\appendixref{app:algorithm_ramideq}. The algorithm also includes an averaging step required by the theoretical convergence analysis. In practice, however, we use the last iterate $x^K$ for reconstruction, as averaging does not improve reconstruction performance in our experiments and is only required for the asymptotic convergence analysis.

\paragraph{Discussion on the convergence of \warmmethod} The convergence of our method follows from the theoretical analysis of the inertial optimization scheme in~\citep{RISP}. For the quadratic MRI data-consistency term, in both single-coil and multi-coil settings (see~\appendixref{app:MRI_as_ip}), and the GS-Denoiser regularizer defined in~\equationref{eq:GSdenoiser} with a DRUNet architecture and Softplus activations, the required regularity conditions are satisfied (see~\appendixref{app:cvanalysis} for details). Under these conditions, the gradient norm at the averaged iterate converges at a rate of $\mathcal{O}(n^{-4/7})$, compared with $\mathcal{O}(n^{-1/2})$ for vanilla gradient descent.
However the empirical convergence observed in practice is substantially faster than these theoretical bounds suggest~\citep{iDEQ,RISP}. In our experiments, the RAM initialization further improves practical convergence, reducing the number of iterations required. In the non-convex setting considered here, it also guides the iterations towards more favorable stationary points yielding improved reconstruction.

\section{Numerical Experiments} \label{sec:numerical_exp}

We evaluate \warmmethod for accelerated MRI reconstruction, considering single-coil MRI with Gaussian noise, generalization across acceleration factors and anatomical domains, and finally $\times 8$ multi-coil MRI reconstruction with Gaussian noise.
We compare \warmmethod against a broad range of baselines: the E2E model RAM~\citep{RAM}, the PnP model RISP~\citep{RISP}, the DEQ-based frameworks ELDER~\citep{ELDER} and \method~\citep{iDEQ}, the diffusion-based models DiffPIR~\citep{Diffpir} and DDRM~\citep{DDRM}, and the unrolled architectures MoDL~\citep{Aggarwal2019} and VarNet~\citep{Sriram2020}. Further details on baseline architectures and training procedures are provided in~\appendixref{app:competing_methods}, while implementation and training details for \warmmethod are given in~\appendixref{app:implementation}. 
Network architectures and pretrained denoiser weights are taken from DeepInverse~\citep{tachella2025deepinverse}. All experiments are conducted on NVIDIA RTX A6000 GPUs with 48 GB of memory.

\subsection{Single-coil MRI reconstruction} \label{subsec:singlecoil}

We consider a 2D single-coil MRI reconstruction problem with Cartesian undersampling in the Fourier domain. The undersampling masks consist of vertical lines generated using a Gaussian sampling strategy~\citep{Schlemper2017}. Low-frequency k-space lines are fully sampled, while high-frequency lines are selected according to a tail-adjusted Gaussian distribution. See~\appendixref{app:single_coil} for the full mathematical formulation. We use the fastMRI dataset~\citep{knoll2020fastmri}, extracting the central slices from 3D volumes. Gaussian complex noise distributed as $\mathcal{N}(0,\sigma^2\operatorname{Id})$ is added to the measurements, with $\sigma=2/255$.

\subsubsection{Comparison with Other Approaches}

We compare \warmmethod against a broad range of reconstruction methods, including hand-crafted priors, pretrained denoisers, diffusion-based approaches, unrolled networks, and other DEQ methods. To account for their long training times, ELDER and \method are trained on 100 images, following the setting considered in~\citep{iDEQ}. We train \warmmethod on both 100 and 500 images to assess its performance under comparable and extended training settings. All methods are evaluated on the same test set.

As reported in~\tableref{table:psnr_mri}, hand-crafted priors (TV and wavelet regularization) provide classical reference baselines but yield lower reconstruction quality. \warmmethod achieves the best PSNR for both training sizes, reaching 28.50~dB with 100 images and 28.56~dB with 500 images. It also achieves the best SSIM (0.64) when trained on 500 images, while obtaining a competitive score of 0.63 with 100 images. The statistical tests reported in~\appendixref{app:stats} further support the significance of these improvements.
The other DEQ methods also perform well, but remain 0.27--0.28~dB below the 500-image version of \warmmethod. In terms of inference time, \warmmethod achieves higher reconstruction quality with substantially less computation than the other DEQ methods, as shown in the right panel of~\figureref{fig:metric_vs_time}. When trained with 500 images, it is approximately 3.2 times faster than \method and 10.5 times faster than ELDER to reach equilibrium.
RAM is particularly fast (1~s) and outperforms the other non-DEQ baselines, although its PSNR remains 0.49~dB below that of \warmmethod. Despite incorporating acquisition physics into its architecture, RAM is trained end-to-end and does not explicitly minimize the variational objective considered in this work. By contrast, \warmmethod uses the RAM output as an initialization for an iterative solver, which refines the reconstruction by minimizing an explicit variational objective. The evolution of this objective during reconstruction is reported in~\appendixref{app:energy}, providing evidence of the energy minimization performed by the DEQ iterations.
Unrolled networks achieve competitive inference times (1.5~s), but show lower reconstruction performance, with MoDL and VarNet respectively 0.60 and 0.96~dB below \warmmethod. Finally, diffusion-based methods achieve performance comparable to MoDL, but remain 0.66--0.85~dB below \warmmethod, while their inference times are substantially higher. The visual comparisons in~\figureref{fig:results_singlemri} further illustrate the ability of \warmmethod to preserve fine image details.

\input{pics/single/knee_brai_figure}
\input{tables/tables_singlecoil_approaches}

\paragraph{Effect of the warm-start}

To isolate warm-start contribution at inference, we evaluate \method (100), trained without a warm-start, but initialized with RAM at inference. This yields a PSNR/SSIM of 28.37~dB/0.63, corresponding to a 0.09~dB improvement over the original \method. The resulting PSNR is only 0.13~dB below that of \warmmethod (100), while inference time decreases from 76 to 23 seconds compared with the non-warm-started \method. These results show that RAM initialization not only accelerates inference but also improves reconstruction quality, potentially by providing a more favorable starting point for optimization in the nonconvex setting.

\paragraph{Training efficiency and stability}

As shown in the left panel of~\figureref{fig:metric_vs_time}, training \method (100) requires 37 hours, with an average of 4,5 minutes per epoch, partly due to the need for at least 100 fixed-point iterations to maintain performance and stability~\citep{iDEQ}. In contrast, \warmmethod requires only 50 iterations per epoch, reducing the average epoch time to 2 minutes and the total training time to 17 hours. This reduction is particularly beneficial for computationally demanding settings such as multi-coil MRI, where the cost of each iteration is approximately doubled. ELDER requires substantially more training time, with a total duration of 21 hours and an average of 17 minutes per epoch. Moreover, training terminates prematurely due to instability.

\begin{figure}[htbp]
    \floatconts
    {fig:metric_vs_time}
    {\caption{
        Training on 100 or 500 images and inference performance for single-coil knee MRI reconstruction.
        \textbf{Left: }PSNR versus training time. ELDER exhibits unstable training, while \method remains stable but computationally expensive. \warmmethod achieves higher PSNR with shorter training time.
        \textbf{Right:} PSNR versus inference time until the stopping criterion is met. \warmmethod achieves higher PSNR, with speedups exceeding $3\times$ over \method and $10\times$ over ELDER.
    }}
    {
        \centering
        \begin{tabular}{cc}
            \includegraphics[width=0.48\linewidth, trim= 0.cm 0.4cm 0.cm 0.3cm, clip]{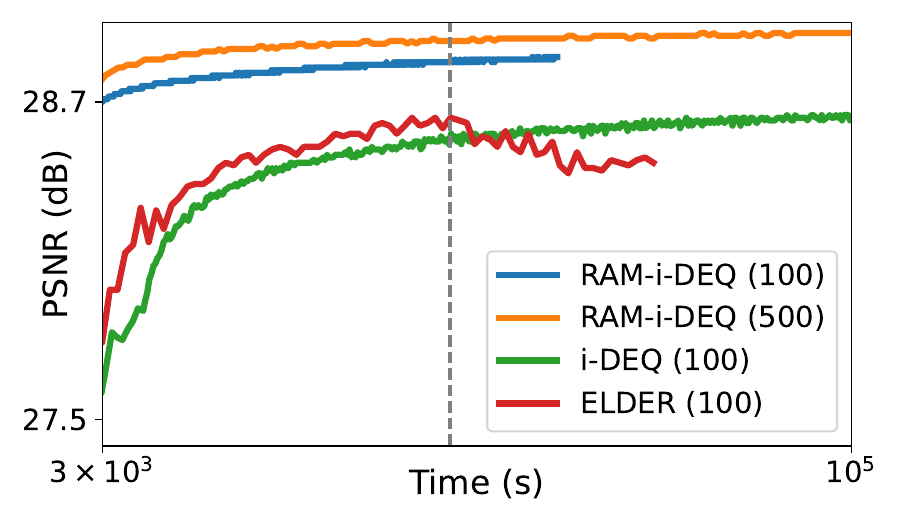} &
            \includegraphics[width=0.48\linewidth, trim= 0.cm 0.4cm 0.cm 0.3cm, clip]{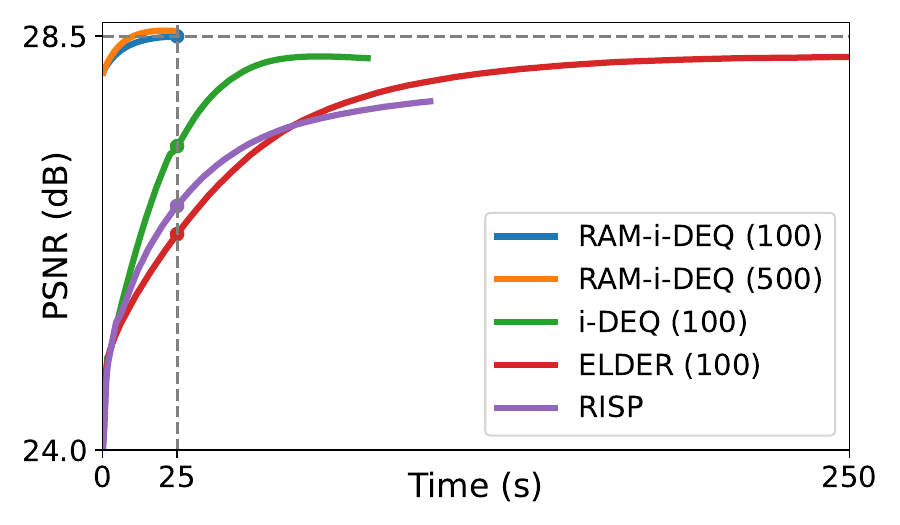}\\
        \end{tabular}
    }
\end{figure}

\subsubsection{Stability Across Sampling Masks}
\label{subsubsec:mask}

We investigate the robustness of \warmmethod to changes in the undersampling rate by training \warmmethod and an unrolled network at acceleration factors of $\times 4$, $\times 8$, and $\times 12$, and evaluating each model at all three factors. We compare their performance with fine-tuned RISP models, as well as RAM and DDRM, which do not require fine-tuning.

As detailed in~\appendixref{app:visual_acc_single}, \warmmethod maintains high reconstruction quality across the tested acceleration factors, consistently ranking among the top three methods across all training configurations. At $\times 8$, all three \warmmethod configurations outperform the generic RAM baseline, achieving PSNR values of 28.44~dB, 28.56~dB, and 28.42~dB for training factors of $\times 4$, $\times 8$, and $\times 12$, respectively, compared with 28.07~dB for RAM. \warmmethod also generalizes well to acceleration factors different from those used during training, exhibiting smaller PSNR drops than the unrolled network and RISP in most cases, while achieving the highest absolute PSNR. This behavior is further supported by the visual results in~\appendixref{app:visual_acc_single}, where \warmmethod yields accurate and sharp reconstructions.

\subsubsection{Stability Across Anatomical Domains}
\label{sec:brain_transfer}

We evaluate the generalization of \warmmethod to brain MRI. We compare the generic methods DDRM and RAM which were designed to handle a wide variety of inverse problems, MoDL trained on either brain or knee images and RISP with hyperparameters optimized for each anatomy. For \warmmethod, we consider three settings: direct transfer from knee MRI, fine-tuning on 500 brain images for 50 epochs, and training from scratch on brain images. Details on fine-tuning and data processing are provided in~\appendixref{app:fine_tuning}. 

As detailed in~\appendixref{app:visual_brain_single}, direct transfer from knee MRI already achieves 34.30~dB PSNR and 0.91 SSIM. It outperforms the brain-trained unrolled network (33.51~dB) and both RISP configurations (32.93 and 33.03~dB), while matching RAM in SSIM.
Fine-tuning \warmmethod on brain images further improves performance to 35.32~dB PSNR, corresponding to a gain of 1.02~dB over direct transfer and exceeding RAM by 0.85~dB. Notably, fine-tuning alone recovers most of the performance achieved by training on brain images (35.46~dB PSNR and 0.92 SSIM), with a gap of only 0.14~dB with \warmmethod trained on brain MRI, showing that fine-tuning avoids costly retraining.
Visual comparisons in~\figureref{fig:results_singlemri} further illustrate the cross-anatomy generalization of \warmmethod.

\subsection{Multi-coil MRI reconstruction}

We consider 2D multi-coil MRI reconstruction using Cartesian undersampled Fourier measurements from fastMRI~\citep{knoll2020fastmri}. Each acquisition contains 20 receiver coils, and we extract the central slices from the original 3D volumes. Gaussian noise with $\sigma=1/255$ is added to the measurements. We use the same undersampling strategy as in~\sectionref{subsec:singlecoil} and train \warmmethod on 500 images. All methods are evaluated on the same test set.

As reported in~\tableref{table:psnr_mri_multi}, \warmmethod achieves the best PSNR and SSIM (34.37~dB and 0.82), outperforming MoDL by 0.39~dB in PSNR. We refer to ~\appendixref{app:stats} for the statistical significance. Among the other methods, RAM and RISP achieve similar PSNR values (31.57 and 31.67~dB, respectively), although RAM was pretrained on single-coil data only~\citep{RAM}. DiffPIR exhibits a substantial performance drop compared with the single-coil setting, while TV and wavelet regularization yield degraded visual reconstructions despite their relatively competitive quantitative scores. Visual comparisons in~\appendixref{app:multicoil_qualitative} further show that \warmmethod better preserves fine details. \warmmethod requires 18~s at inference, compared with 0.5~s for MoDL and 1~s for RAM. It is nevertheless faster than other iterative reconstruction methods such as RISP (36~s) and DiffPIR (111~s).

We further assess the cross-anatomy and acceleration-factor generalization of \warmmethod. As detailed in~\appendixref{app:multicoil_generalization}, \warmmethod achieves the best generalization performance across both settings, outperforming RAM and the unrolled baseline when transferred from knee to brain MRI or evaluated with a different undersampling mask, while retaining the physical grounding and interpretability provided by an explicit variational objective.

\input{tables/tables_multicoil_approaches}

\section{Conclusion and Limitations} \label{sec:ccl}
We introduced \warmmethod, a RAM-initialized inertial DEQ for accelerated MRI reconstruction. By combining a physics-informed initialization with variational refinement, our method retains an explicit energy-minimization framework while reducing the number of fixed-point iterations by a factor of 3 to 10 compared with competing DEQ approaches. Experiments on single-coil and multi-coil MRI demonstrate state-of-the-art reconstruction, together with strong generalization across acceleration factors and anatomical domains.

Overall, \warmmethod offers a compromise between the speed of purely E2E methods and the interpretability of optimization-based approaches. Although its inference remains slower than that of E2E methods, it provides the additional benefit of an explicit variational formulation. The practical choice between these approaches therefore depends on the relative importance of inference speed and the guarantees associated with variational optimization. Future work will investigate the extension of \warmmethod to large-scale 3D MRI, opening the way to its application to volumetric reconstruction.



\clearpage  

\midlacknowledgments{AC, BD and NP gratefully acknowledges funding from the French Research Agency through the
ANR-23-CE45-002 Holibrain, ANR-25-CE19-5558 OPLA and ANR-26-CE45-3498-01 ROCK-AI.}

\section*{AI Use Statement}

Large language models (LLMs) were used to assist with writing, including improving phrasing, correcting grammar, and refining the manuscript's language. They were also used to generate simple auxiliary code, such as code for plotting figures and writing comments, but not to implement the proposed algorithm.
LLMs were not used to generate research ideas or directions, formulate the scientific contributions, or establish or prove the theoretical results.

\section*{Broader Impact}

This work on MRI reconstruction using deep equilibrium models may have several societal implications. First, although our method is designed for medical imaging, the underlying reconstruction techniques could be adapted to other imaging tasks and potentially misused to create or enhance deceptive visual content, including deepfakes and impersonation. Second, as a deep learning-based approach, our method may inherit and amplify biases present in its training data. This is particularly important in medical imaging, where such biases could lead to unequal reconstruction quality across patient populations or acquisition settings. Finally, training these models incurs environmental costs through energy consumption and associated carbon emissions. However, the reduced inference time compared with conventional DEQ and iterative methods may partially mitigate these costs during deployment.

\appendix

\input{appendix}

\newpage

\bibliography{bib}

\end{document}

%% file: packages.tex
\usepackage{mathtools}
\usepackage{bm}

\usepackage{booktabs}
\usepackage{array}
\usepackage{hhline}
\usepackage{wrapfig}

\usepackage{tikz}       
\usetikzlibrary{spy}    
\usetikzlibrary{calc, fit, tikzmark}   

\pgfdeclarelayer{background}
\pgfsetlayers{background,main}

\usepackage[table]{xcolor}
\usepackage[most]{tcolorbox}
\usepackage{multirow}
\usepackage{colortbl}
\usepackage{xspace}
\usepackage{pifont}
\usepackage{enumitem}

\definecolor{sagepastel}{HTML}{DCE8DF}
\definecolor{sagedark}{HTML}{829B88}

\definecolor{iDEQbg}{RGB}{220,235,220}
\definecolor{backbg}{RGB}{220,230,245}
\definecolor{RAMbg}{RGB}{245,225,210}
\definecolor{forbg}{RGB}{235,220,240}

\definecolor{bestgreen}{HTML}{008000}
\definecolor{secondorange}{HTML}{E67E22}
\definecolor{thirdred}{HTML}{C0392B}

\newcommand{\best}[1]{\textcolor{bestgreen}{#1}}
\newcommand{\second}[1]{\textcolor{secondorange}{#1}}
\newcommand{\third}[1]{\textcolor{thirdred}{#1}}
\newcommand{\TiDEQ}{$T_\theta^{iDEQ}$}

\definecolor{siggray}{gray}{0.88}
\definecolor{nonsiggray}{gray}{0.62}

\definecolor{siglight}{HTML}{D9D9D9}
\definecolor{sigmedium}{HTML}{A6A6A6}
\definecolor{sigdark}{HTML}{666666}

%% file: math.tex
\DeclareMathOperator*{\argmin}{arg\,min}

\newcommand{\method}{i-DEQ\xspace}

\newcommand{\warmmethod}{RAM-i-DEQ\xspace}

\newtheorem{assumption}{Assumption}

%% file: intro.tex
Magnetic resonance imaging (MRI) is a non-invasive imaging modality that provides detailed information on tissue anatomy, composition, and function without ionising radiation, making it valuable for a wide range of clinical applications~\citep{Hricak2021}. However, acquiring fully sampled k-space measurements can be time-consuming. Undersampling k-space is therefore widely used to accelerate acquisition, at the cost of aliasing artefacts and degraded image quality~\citep{bernstein2004,brown2014,Munoz2023}.

Mathematically, MRI reconstruction consists in recovering an unknown image $x\in\mathbb{C}^N$ from noisy, undersampled measurements $y\in\mathbb{C}^M$~\citep{pruessmann1999}, modeled as 
\begin{equation*}
    y=\mathcal{A}x+\varepsilon,
\end{equation*}
where $\mathcal{A}:\mathbb{C}^N\to\mathbb{C}^M$ is the linear acquisition operator and $\varepsilon$ denotes complex Gaussian noise (see details in Appendix~\ref{app:MRI_as_ip}). Since undersampling makes the reconstruction problem ill-posed, a common variational formulation is maximum a posteriori (MAP) estimation
\begin{equation}
    \hat{x}\in\arg\min_{x\in\mathbb{C}^N} F(x), \qquad
    F(x) =
    \frac{1}{2}\|\mathcal{A}x-y\|_2^2
    +
    \lambda\mathcal{R}(x),
    \label{eq:variational_reconstruction}
\end{equation}
where the data-fidelity term enforces consistency with the measurements, $\mathcal{R}$ encodes prior information about the image~\citep{engl1996regularization} and $\lambda\ge 0$ is a parameter weighting the influence of data consistency with respect to regularization.

While traditional MRI reconstruction methods rely on handcrafted priors~\citep{pruessmann1999,Lustig2007,Shin2013}, deep learning has substantially improved MRI reconstruction by learning image priors directly from data. End-to-end (E2E) networks directly map undersampled measurements to reconstructed images~\citep{Zhu2018,Oh2020}. Some approaches incorporate the acquisition model in their architecture, such as the Reconstruct Anything Model (RAM)~\citep{RAM}, while unrolled networks combine learned priors and data-consistency operations within optimization-inspired architectures~\citep{monga_algorithm_2020,Schlemper2017,Aggarwal2019,Sriram2020,Hammernik2017}. However, their outputs cannot be interpreted as minimizers of a predefined variational objective such as~\equationref{eq:variational_reconstruction}. Model-based deep learning (MBDL) seeks to address this limitation by retaining the acquisition model and, where possible, an explicit variational formulation~\citep{Hertrich2026}. This includes Plug-and-Play (PnP) methods, which incorporate learned denoisers into iterative algorithms~\citep{venkatakrishnan2013plug}, and approaches based on explicit learned regularization~\citep{combettes2020lipschitz,HuraultGSD,romano2017red,Reehorst2019}. Nevertheless, iterative reconstruction remains computationally expensive. We refer to Appendix~\ref{app:related_works} for a detailed discussion of the different approaches.

Deep equilibrium (DEQ) models provide a promising framework for embedding learned reconstruction operators within iterative model-based formulations~\citep{bai_multiscale_2020,Gilton2021DEQImaging}. In particular, \method~\citep{iDEQ} combines an inertial variational framework with an explicit learned nonconvex regularizer, enabling accelerated convergence. Unlike conventional PnP approaches, DEQ learns a problem-specific regularizer rather than relying on a denoiser. However, computing the equilibrium requires solving a costly fixed-point equation~\citep{bai2021deq,lin_consistency_2026,winston_monotone_2021}, which can hinder the practical deployment of DEQ models in practical MRI reconstruction pipelines.

Learned initializations have been explored to accelerate fixed-point algorithms~\citep{Rajiv_warm} and potentially non-convex variational reconstruction in medical imaging~\citep{LoliPiccolomini2025,Desier2026, dudoignon2026accelerating}. Unlike these approaches, which train neural networks to initialize handcrafted optimization algorithms, we leverage a pretrained RAM reconstruction to initialize \method during training and inference. This provides an informative starting point for the DEQ iterations while retaining the explicit variational formulation of \method. Such an initialization may also alleviate the sensitivity of DEQ solvers to initialization in non-convex settings~\citep{DEQ_Poisson}.

\paragraph{Contributions}
In this work, we introduce a RAM-initialized \method framework for accelerated MRI reconstruction (see Figure~\ref{fig:algo_blocks}). Our main contributions are:

\begin{itemize}[leftmargin=12pt]
    \item We introduce a physics-informed warm-start strategy with RAM~\citep{RAM}, using its reconstruction to initialize \method~\citep{iDEQ}. This allows us to retain the explicit variational formulation and energy minimization framework of \method.
    \item We show that using the RAM initialization during  training and inference accelerates the convergence of \method, while improving the quality of the MRI reconstruction (see Fig.~\ref{fig:metric_vs_time}).
     \item We provide a comparison with different state-of-the-art methods on three MR data sets, investigating reconstruction quality and generalization across undersampling rates and anatomical domains.
\end{itemize}

%% file: pics/single/knee_brai_figure.tex
\begin{figure*}[htbp]
\floatconts
{fig:results_singlemri}
{\caption{Qualitative MRI reconstruction results at an acceleration factor of $\times 8$. Single-coil MRI reconstruction using different methods trained on knee (k) or fine-tuned on brain (b) images. The zoomed-in regions highlight fine structural details. \warmmethod achieves the best reconstruction quality among the compared methods, while the knee-trained model also provides competitive results on brain MRI.}}
{
\centering
\begin{tabular}{@{}c@{\hskip 1mm}c@{\hskip 1mm}c@{\hskip 1mm}c@{\hskip 1mm}c@{}}

\begin{tikzpicture}[spy using outlines={rectangle, orange, magnification=2, size=1.5cm}]
\node (img) {\includegraphics[width=0.18\textwidth, trim=0.8cm 0.5cm 0.8cm 1cm, clip]{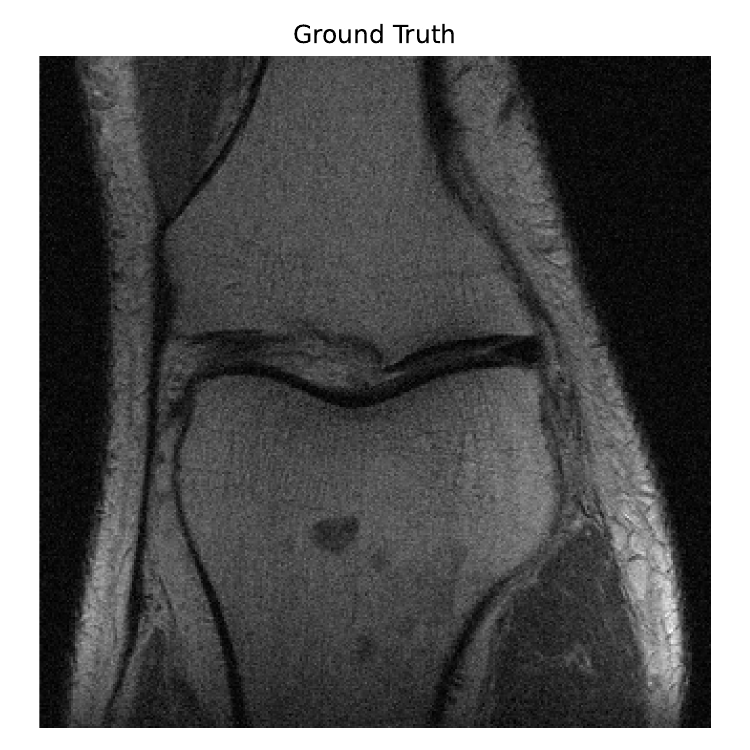}};
\spy on ($(img.center)+(-0.85,-1)$) in node [anchor=south east] at ($(img.south east)+(-0.05,0.05)$);
\end{tikzpicture}
&
\begin{tikzpicture}[spy using outlines={rectangle, orange, magnification=2, size=1.5cm}]
\node (img) {\includegraphics[width=0.18\textwidth, trim=1.3cm 0.5cm 1.3cm 2cm, clip]{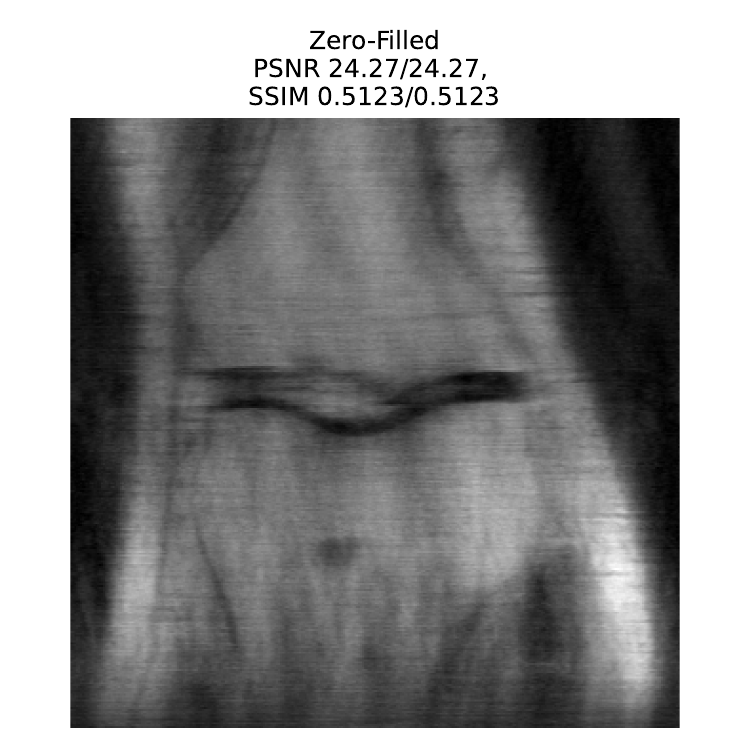}};
\spy on ($(img.center)+(-0.85,-1)$) in node [anchor=south east] at ($(img.south east)+(-0.05,0.05)$);
\end{tikzpicture}
&
\begin{tikzpicture}[spy using outlines={rectangle, orange, magnification=2, size=1.5cm}]
\node (img) {\includegraphics[width=0.18\textwidth, trim=1cm 0.5cm 1cm 1.5cm, clip]{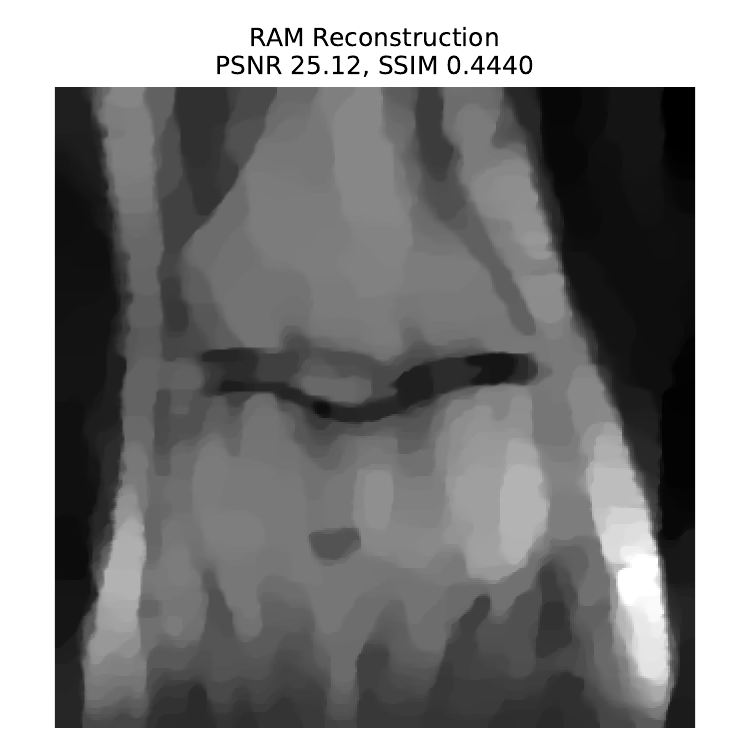}};
\spy on ($(img.center)+(-0.85,-1)$) in node [anchor=south east] at ($(img.south east)+(-0.05,0.05)$);
\end{tikzpicture}
&
\begin{tikzpicture}[spy using outlines={rectangle, orange, magnification=2, size=1.5cm}]
\node (img) {\includegraphics[width=0.18\textwidth, trim=1cm 0.5cm 1cm 1.5cm, clip]{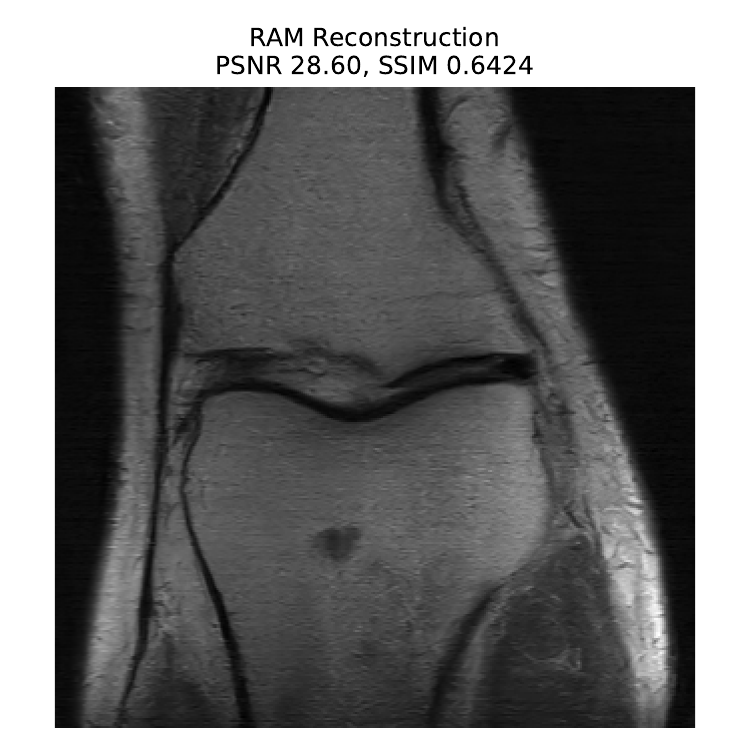}};
\spy on ($(img.center)+(-0.85,-1)$) in node [anchor=south east] at ($(img.south east)+(-0.05,0.05)$);
\end{tikzpicture}
&
\begin{tikzpicture}[spy using outlines={rectangle, orange, magnification=2, size=1.5cm}]
\node (img) {\includegraphics[width=0.18\textwidth, trim=1cm 0.5cm 1cm 1.5cm, clip]{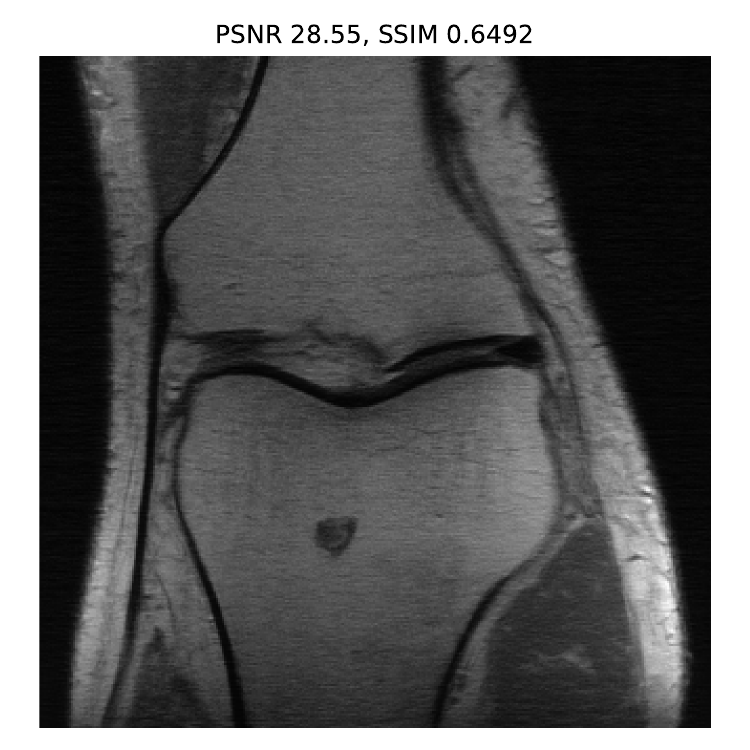}};
\spy on ($(img.center)+(-0.85,-1)$) in node [anchor=south east] at ($(img.south east)+(-0.05,0.05)$);
\end{tikzpicture}
\\
Ground Truth & Zero-filled & TV & RAM & MoDL k\\
PSNR/SSIM & 24.27/0.51 & 25.12/0.44 & 28.60/0.64 & 28.55/0.65 \\

\begin{tikzpicture}[spy using outlines={rectangle, orange, magnification=2, size=1.5cm}]
\node (img) {\includegraphics[width=0.18\textwidth, trim=1cm 0.5cm 1cm 1.5cm, clip]{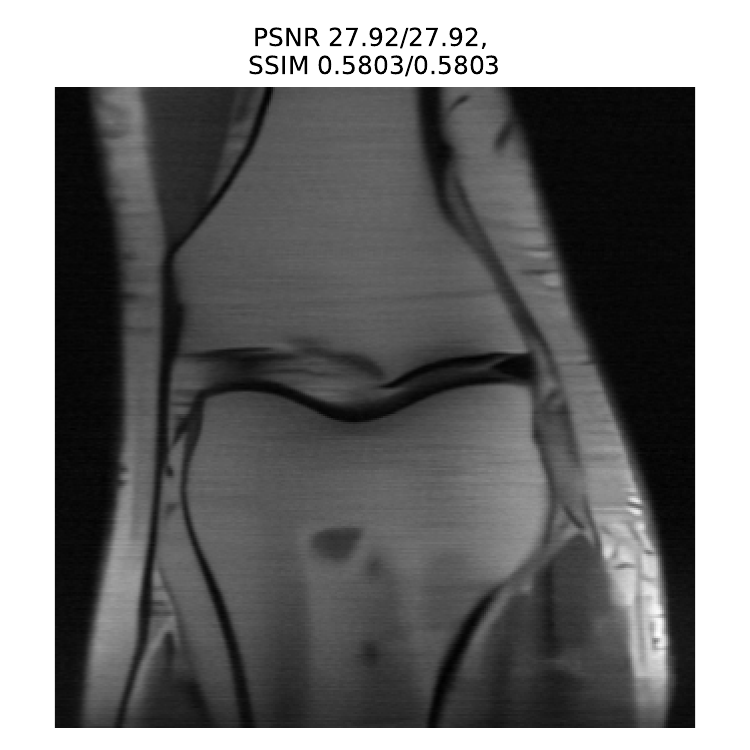}};
\spy on ($(img.center)+(-0.85,-1)$) in node [anchor=south east] at ($(img.south east)+(-0.05,0.05)$);
\end{tikzpicture}
&
\begin{tikzpicture}[spy using outlines={rectangle, orange, magnification=2, size=1.5cm}]
\node (img) {\includegraphics[width=0.18\textwidth, trim=1cm 0.5cm 1cm 1.5cm, clip]{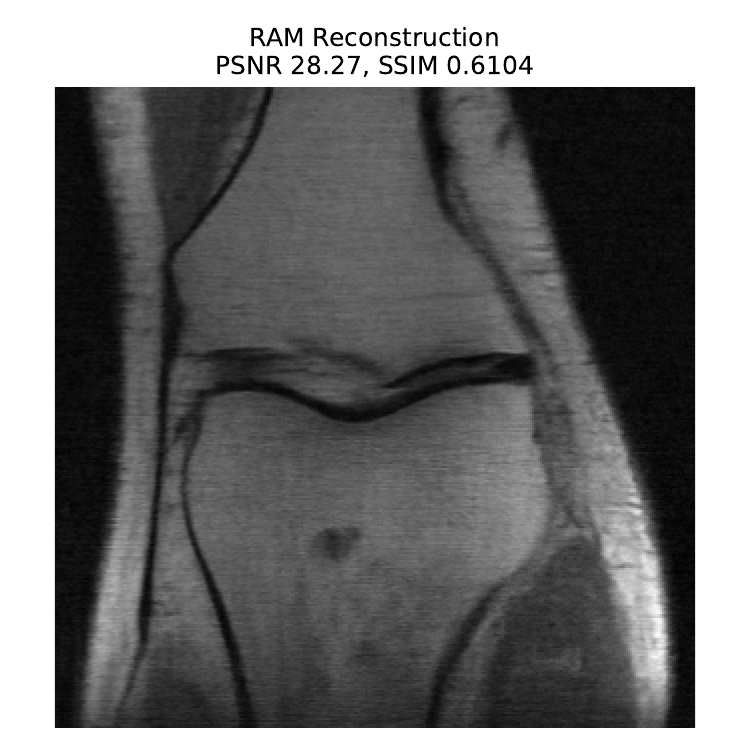}};
\spy on ($(img.center)+(-0.85,-1)$) in node [anchor=south east] at ($(img.south east)+(-0.05,0.05)$);
\end{tikzpicture}
&
\begin{tikzpicture}[spy using outlines={rectangle, orange, magnification=2, size=1.5cm}]
\node (img) {\includegraphics[width=0.18\textwidth, trim=1cm 0.5cm 1cm 1.5cm, clip]{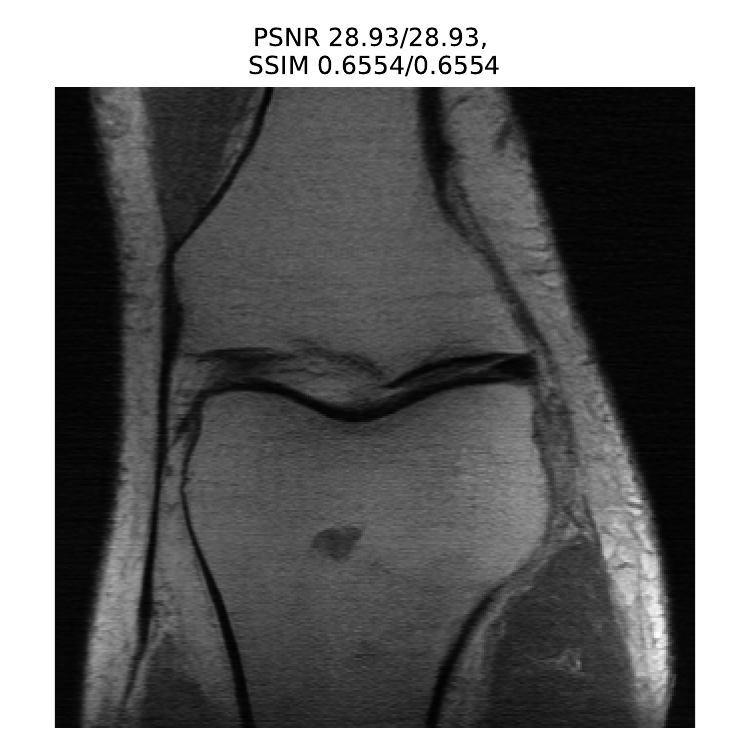}};
\spy on ($(img.center)+(-0.85,-1)$) in node [anchor=south east] at ($(img.south east)+(-0.05,0.05)$);
\end{tikzpicture}
&
\begin{tikzpicture}[spy using outlines={rectangle, orange, magnification=2, size=1.5cm}]
\node (img) {\includegraphics[width=0.18\textwidth, trim=1cm 0.5cm 1cm 1.5cm, clip]{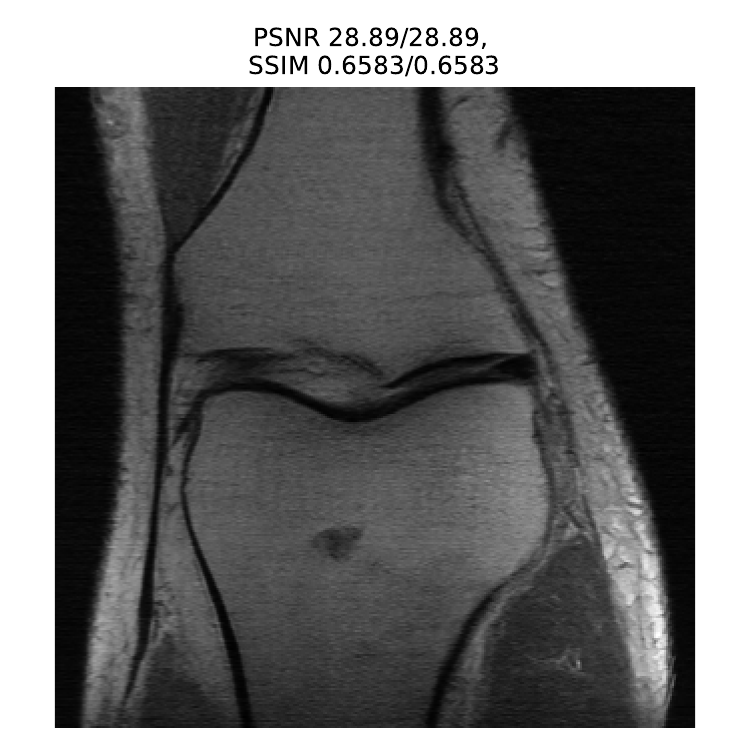}};
\spy on ($(img.center)+(-0.85,-1)$) in node [anchor=south east] at ($(img.south east)+(-0.05,0.05)$);
\end{tikzpicture}
&
\begin{tikzpicture}[spy using outlines={rectangle, orange, magnification=2, size=1.5cm}]
\node (img) {\includegraphics[width=0.18\textwidth, trim=1cm 0.5cm 1cm 1.5cm, clip]{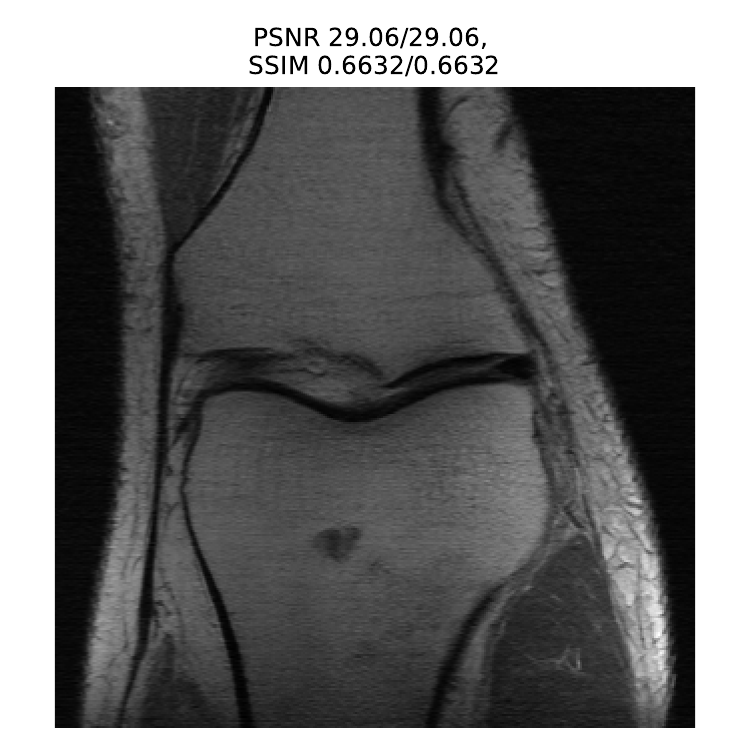}};
\spy on ($(img.center)+(-0.85,-1)$) in node [anchor=south east] at ($(img.south east)+(-0.05,0.05)$);
\end{tikzpicture}
\\
RISP & DiffPIR & ELDER k& \method k& \warmmethod k\\
27.92/0.58 & 28.27/0.61 & 28.93/0.66 & 28.89/0.66 & 29.06/0.66
\\
\begin{tikzpicture}[spy using outlines={rectangle, orange, magnification=1.5, size=1.5cm}]
\node (img) {\includegraphics[width=0.18\textwidth, trim=0.8cm 0.5cm 0.8cm 1cm, clip]{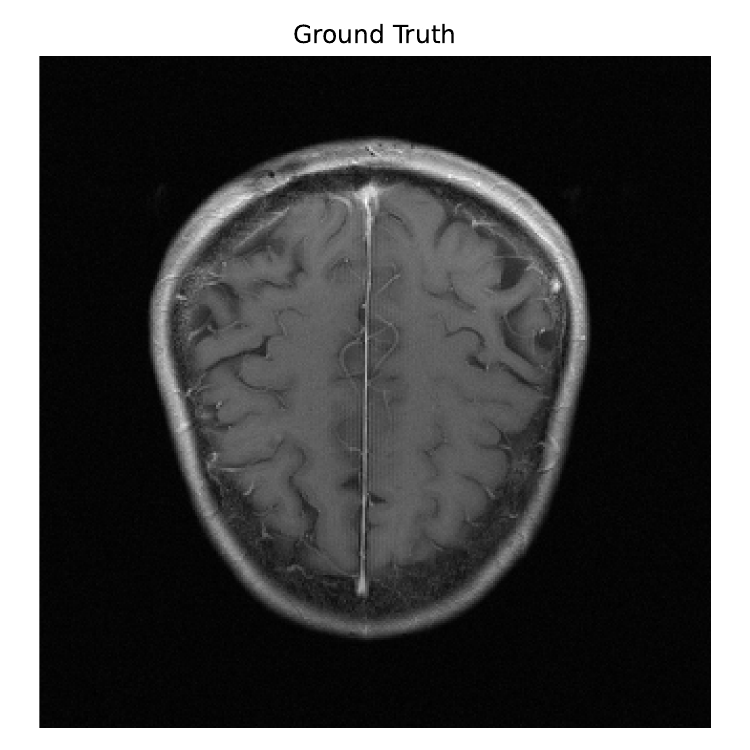}};
\spy on ($(img.center)+(-0.3,0.75)$) in node [anchor=south east] at ($(img.south east)+(-0.05,0.05)$);
\end{tikzpicture}
&
\begin{tikzpicture}[spy using outlines={rectangle, orange, magnification=1.5, size=1.5cm}]
\node (img) {\includegraphics[width=0.18\textwidth, trim=1.3cm 0.5cm 1.3cm 2cm, clip]{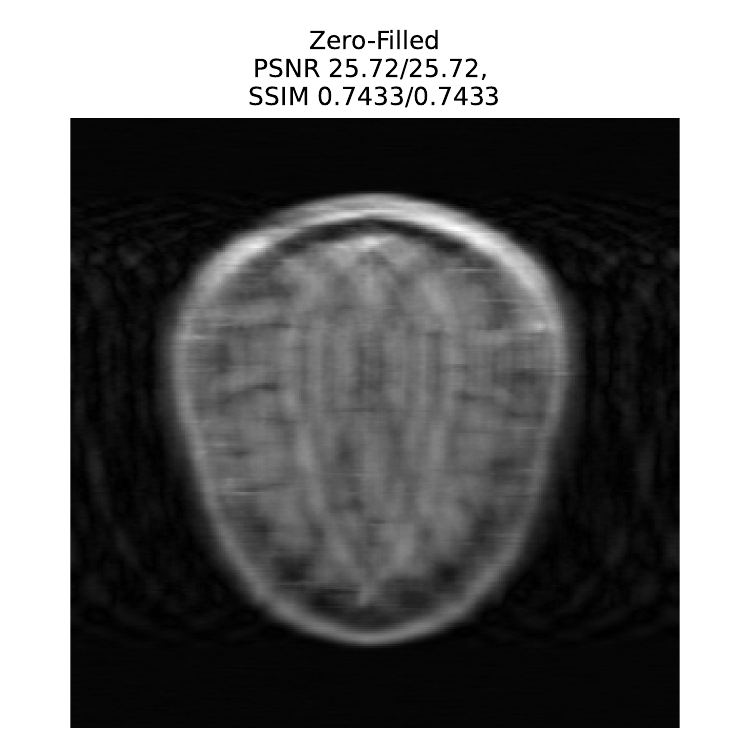}};
\spy on ($(img.center)+(-0.3,0.75)$) in node [anchor=south east] at ($(img.south east)+(-0.05,0.05)$);
\end{tikzpicture}
&
\begin{tikzpicture}[spy using outlines={rectangle, orange, magnification=1.5, size=1.5cm}]
\node (img) {\includegraphics[width=0.18\textwidth, trim=1cm 0.5cm 1cm 1.5cm, clip]{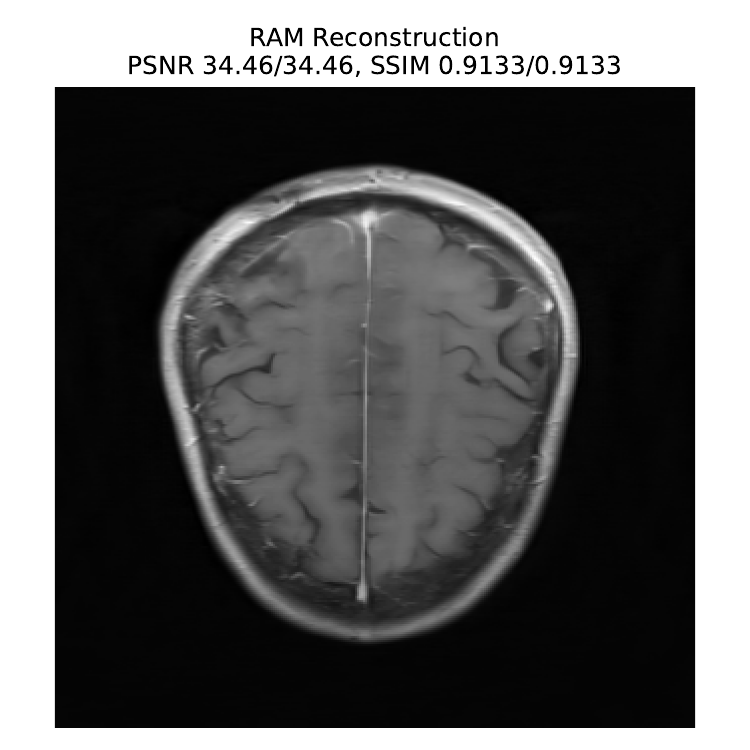}};
\spy on ($(img.center)+(-0.3,0.75)$) in node [anchor=south east] at ($(img.south east)+(-0.05,0.05)$);
\end{tikzpicture}
&
\begin{tikzpicture}[spy using outlines={rectangle, orange, magnification=1.5, size=1.5cm}]
\node (img) {\includegraphics[width=0.18\textwidth, trim=1cm 0.5cm 1cm 1.5cm, clip]{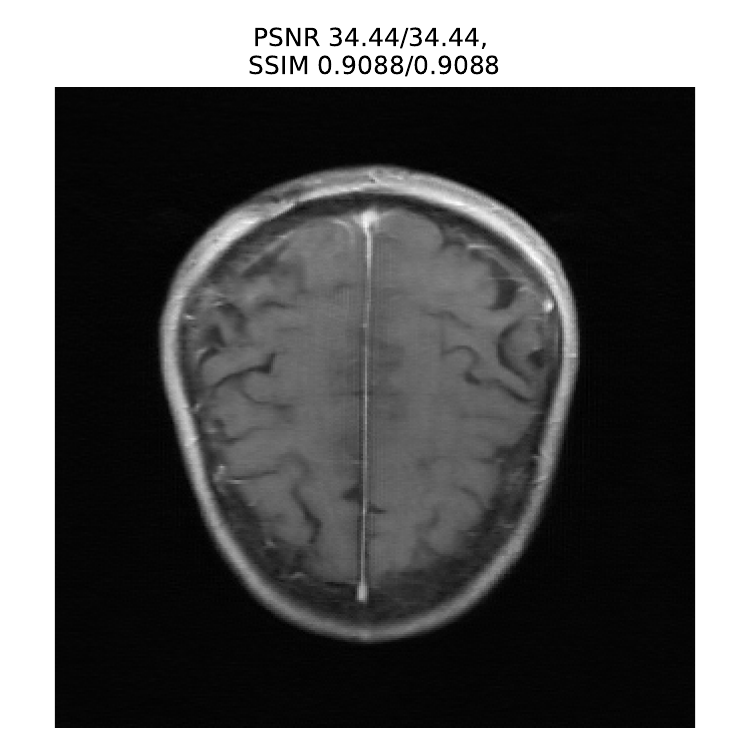}};
\spy on ($(img.center)+(-0.3,0.75)$) in node [anchor=south east] at ($(img.south east)+(-0.05,0.05)$);
\end{tikzpicture}
&
\begin{tikzpicture}[spy using outlines={rectangle, orange, magnification=1.5, size=1.5cm}]
\node (img) {\includegraphics[width=0.18\textwidth, trim=1cm 0.5cm 1cm 1.5cm, clip]{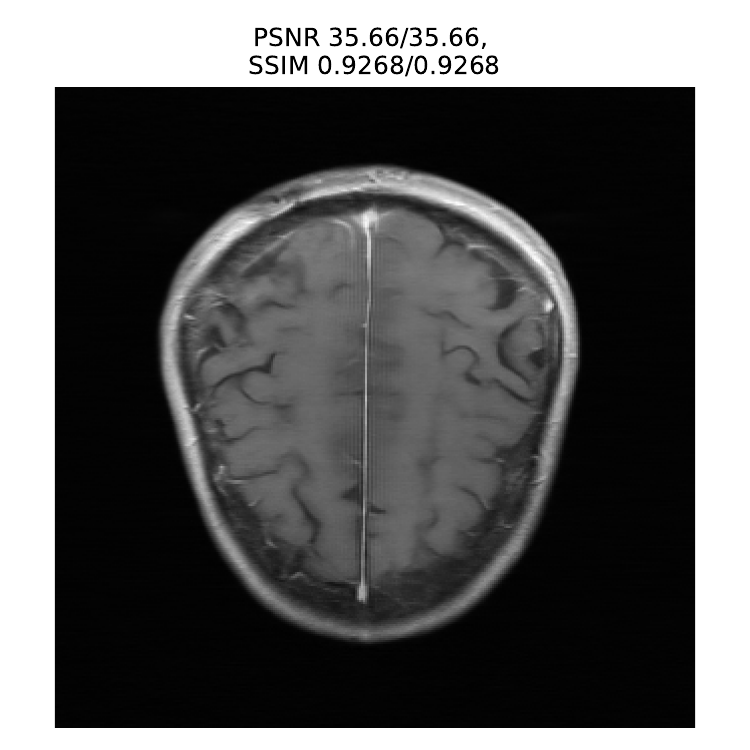}};
\spy on ($(img.center)+(-0.3,0.75)$) in node [anchor=south east] at ($(img.south east)+(-0.05,0.05)$);
\end{tikzpicture}
\\
Ground Truth & Zero-filled & RAM &\warmmethod k & \warmmethod b \\
PSNR/SSIM & 25.72/0.74 & 34.46/0.91 & 34.44/0.91 & 35.66/0.93
\end{tabular}
}
\end{figure*}

%% file: tables/tables_singlecoil_approaches.tex
\begin{table}[htbp]
\floatconts
    {table:psnr_mri}
    {\caption{Quantitative comparison for $\times 8$ single-coil MRI reconstruction. Inference time is evaluated for a batch of 20 images. Best and second-best values are highlighted in green and orange, respectively. \warmmethod achieves the best overall performance while being 3--10 times faster than other DEQ methods.}}
    {
        \centering
        \setlength{\tabcolsep}{4pt}
        \renewcommand{\arraystretch}{0.9}
        \resizebox{\linewidth}{!}{
        \begin{tabular}{
        l c c c c c c c c c c c
        !{\color{black}\vrule width 0.5pt}
        >{\bfseries}c
        >{\bfseries}c
        }
        \toprule
        &
        & \multicolumn{2}{c}{Hand-Crafted}
        & E2E
        & \multicolumn{2}{c}{Unrolling}
        & PnP
        & \multicolumn{2}{c}{Diffusion}
        & \multicolumn{4}{c}{DEQ} \\
        \cmidrule(lr){3-4}
        \cmidrule(lr){5-5}
        \cmidrule(lr){6-7}
        \cmidrule(lr){8-8}
        \cmidrule(lr){9-10}
        \cmidrule(lr){11-14}

        Metric
        & Zero-filled
        & TV & Wavelet
        & RAM & MoDL & VarNet
        & RISP
        & DiffPIR & DDRM
        & ELDER & \method
        & \warmmethod
        & \warmmethod \\

        \midrule
        \# train
        & -
        & - & -
        & Pretrained & 500 & 500
        & Pretrained
        & Pretrained & Pretrained
        & 100 & 100
        & 100 & 500 \\

        \midrule
        PSNR
        & 24.04 & 25.33 & 24.20
        & 28.07 & 27.96 & 27.60
        & 27.94
        & 27.71 & 27.90
        & 28.29 & 28.28
        & \second{28.50} & \best{28.56} \\

        SSIM
        & 0.50 & 0.44 & 0.50
        & 0.61 & 0.62 & 0.61
        & 0.56
        & 0.59 & 0.59
        & 0.62 & \second{0.63}
        & \second{0.63} & \best{0.64} \\

        Time (s)
        & -
        & 55 & 4
        & \best{1} & \second{1.5} & \second{1.5}
        & 109
        & 92 & 160
        & 253 & 76
        & 26 & 24 \\

        \bottomrule
        \end{tabular}
        }
    }
\end{table}

%% file: tables/tables_multicoil_approaches.tex
\begin{table}[htbp]
\floatconts
    {table:psnr_mri_multi}
    {\caption{Quantitative comparison of PSNR and SSIM for multi-coil MRI reconstruction across state-of-the-art approaches. Inference time is evaluated for a batch of 10 images. Best and second-best PSNR values are highlighted in green and orange, respectively. \warmmethod achieves the highest reconstruction quality.}}
    {
        \centering
        \setlength{\tabcolsep}{4pt}
        \renewcommand{\arraystretch}{0.9}
        \resizebox{0.85\linewidth}{!}{
        \begin{tabular}{l c c c c c c c 
        !{\color{black}\vrule width 0.5pt}
        >{\bfseries}c}
        \toprule
        &
        & \multicolumn{2}{c}{Hand-Crafted}
        & E2E & PnP & Diffusion & Unrolling & DEQ \\
        \cmidrule(lr){3-4} \cmidrule(lr){5-5}
        \cmidrule(lr){6-6} \cmidrule(lr){7-7}
        \cmidrule(lr){8-8} \cmidrule(lr){9-9}
        Metric
        & Zero-filled
        & TV & Wavelet
        & RAM
        & RISP
        & DiffPIR
        & MoDL
        & \warmmethod\\
        \midrule
        PSNR
        & 28.44 & 31.16 & 31.85 & 31.57 & 31.67 & 29.70 & \second{33.98} & \best{34.37} \\
        SSIM
        & 0.69 & 0.72 & \second{0.76} & 0.75 & 0.73 & 0.71 & \best{0.82} & \best{0.82} \\
        Time (s)
        & / & 30 & 4 & \second{1} & 36 & 111 & \best{0.5} & 18 \\
        \bottomrule
        \end{tabular}
        }
    }
\end{table}

%% file: appendix.tex
\section{MRI reconstruction as an inverse problem} \label{app:MRI_as_ip}

\subsection{Optimization} \label{app:optim}

Gradient descent (GD) is a standard iterative method for solving problem given by~\equationref{eq:variational_reconstruction}~\citep{cauchy1847methode}. Given an initial estimate $x^0$ and a step size $\tau > 0$, the iterates are defined as
\begin{equation*}\label{eq:GD}
    x^{(k+1)} = x^{(k)} - \tau \nabla F(x^{(k)}).
\end{equation*}
While this update can be applied to non-convex objectives, its classical convergence guarantees typically rely on convexity and suitable smoothness assumptions.

For a composite objective $F=f+g$, where $f$ is differentiable and $g$ may be non-smooth, proximal gradient descent (PGD) can be employed~\citep{combettes2011proximal,parikh2014proximal}. At each iteration, PGD first takes a gradient step on the smooth term $f$, followed by a proximal step associated with $g$. The update is given by
\begin{equation*}
x^{k+1} = \operatorname{prox}_{\tau g}
\big(x^k - \tau \nabla f(x^k)\big),\quad
\operatorname{prox}_{\tau g}(x)
= \argmin_{u \in \mathbb{R}^d}
\left\{
g(u) + \frac{1}{2\tau}\|u-x\|^2
\right\}.
\end{equation*}
When $g$ is proper, lower-semicontinuous, and convex, this proximal operator is well-defined and single-valued. PGD also admits convergence guarantees under standard convexity and smoothness assumptions, although non-convex variants can be considered under more restrictive conditions.

\subsection{Single-Coil MRI}
\label{app:single_coil}

For single-coil Cartesian MRI, the acquisition operator is defined as
\begin{equation*}
    \mathcal{A}=\mathcal{M}\mathcal{F},
\end{equation*}
where $\mathcal{F}$ denotes the unitary Fourier transform and $\mathcal{M}$ is a binary sampling mask in the Fourier domain. The undersampled measurements $y$ are assumed to be corrupted by additive Gaussian noise and supported on the sampling mask, i.e., $\mathcal{M}y=y$. The corresponding data-fidelity term is
\begin{equation*}
    f(x,y)=\frac{1}{2}\|\mathcal{A}x-y\|_2^2,
\end{equation*}
whose gradient with respect to $x$ is
\begin{equation*}
    \nabla f(x,y)
    =\mathcal{A}^*(\mathcal{A}x-y)
    =\mathcal{F}^*\mathcal{M}
    \bigl(\mathcal{F}x-y\bigr).
\end{equation*}
Since $\mathcal{F}$ is unitary and $\mathcal{M}$ is a binary sampling mask, the gradient is $1$-Lipschitz.

The proximal operator of the data-fidelity term is defined as
\begin{equation*}
    \operatorname{prox}_{\tau f}(x^k)
    =
    \arg\min_x
    \left\{
        \frac{1}{2}\|\mathcal{A}x-y\|_2^2
        +\frac{1}{2\tau}\|x-x^k\|_2^2
    \right\}.
\end{equation*}
Using the unitary Fourier transform and the binary nature of the sampling mask, it admits the following closed-form expression:
\begin{equation*}
    \operatorname{prox}_{\tau f}(x^k)
    =
    \mathcal{F}^*
    \left(
        \frac{\mathcal{F}x^k+\tau\mathcal{M}y}
        {1+\tau\mathcal{M}}
    \right),
\end{equation*}
where the division is performed component-wise.

In our single-coil experiments, the reference images are magnitude-only reconstructions. We therefore use a real-valued representation of the image, effectively fixing its phase to zero. This is a modeling simplification consistent with the magnitude-only targets, rather than a general property of single-coil MRI measurements, which may contain non-zero phase. This choice also allows us to use real-valued denoisers, as pretrained GS-Denoisers for complex-valued MRI data are not available.

\subsection{Multi-Coil MRI}
\label{app:multicoil}

For multi-coil Cartesian MRI, the acquisition operator is defined as
\begin{equation*}
    \mathcal{A}=\mathcal{M}\mathcal{F}\mathcal{S},
\end{equation*}
where $\mathcal{S}$ applies the coil sensitivity maps to the image, $\mathcal{F}$ denotes the unitary Fourier transform applied independently to each coil, and $\mathcal{M}$ is the binary Cartesian sampling mask applied to the resulting k-space data. The undersampled measurements $y$ are assumed to be supported on the sampling mask, i.e., $\mathcal{M}y=y$. The data-fidelity term is
\begin{equation*}
    f(x,y)=\frac{1}{2}\|\mathcal{A}x-y\|_2^2,
\end{equation*}
with gradient
\begin{equation*}
    \nabla f(x,y)
    =\mathcal{A}^*(\mathcal{A}x-y)
    =\mathcal{S}^*\mathcal{F}^*
    \left[
        \mathcal{M}
        \bigl(\mathcal{F}\mathcal{S}x-y\bigr)
    \right].
\end{equation*}
Assuming normalized coil sensitivity maps such that
$\|\mathcal{S}^*\mathcal{S}\|_2=1$, the Lipschitz constant of this gradient satisfies
\begin{equation*}
    L\leq\|\mathcal{S}^*\mathcal{S}\|_2=1,
\end{equation*}
owing to the unitarity of the Fourier transform and the non-expansiveness of the binary sampling mask.

The proximal operator of the multi-coil data-fidelity term is given by
\begin{equation*}
    \operatorname{prox}_{\tau f}(x^k)
    =
    \left(I+\tau\mathcal{A}^*\mathcal{A}\right)^{-1}
    \left(x^k+\tau\mathcal{A}^*y\right).
\end{equation*}
Unlike in the single-coil case, this expression does not admit an efficient element-wise closed-form solution in the Fourier domain, due to the spatially varying coil sensitivity maps. Its evaluation therefore requires solving the associated linear system, typically using an iterative solver such as conjugate gradients (CG).

Finally, the reconstructed complex-valued image is converted into a magnitude image using the root-sum-of-squares (RSS) combination of the coil images:
\begin{equation*}
    x_{\mathrm{RSS}}
    =
    \sqrt{\sum_{c=1}^{C}|S_c x|^2},
\end{equation*}
where $S_c$ denotes the sensitivity operator associated with coil $c$. This magnitude combination is performed after reconstruction and does not imply that the underlying complex-valued image has zero phase.

\section{Related Approaches} \label{app:related_works}

\subsection{Hand-Crafted Priors}
\label{app:handcrafted_priors}

Hand-crafted priors incorporate explicit regularization terms into variational formulations of inverse problems. Two common examples are Total Variation (TV), which promotes piecewise-smooth images by penalizing spatial gradients~\citep{Rudin1992,Chambolle2004}, and wavelet regularization, which exploits image sparsity in transform domains through $\ell_1$ penalization~\citep{Daubechies1992,Donoho1995}. These methods provide interpretable reconstruction objectives that can be efficiently optimized using proximal algorithms~\citep{BeckTeboulle2009,ChambollePock2011}. However, their predefined regularization structures may limit their ability to capture complex image statistics.

\subsection{Plug-and-Play and Accelerated RED Priors}
\label{app:pnp_red}

Plug-and-Play (PnP)~\citep{venkatakrishnan2013plug} and Regularization by Denoising (RED)~\citep{romano2017red, Reehorst2019} integrate pretrained denoisers into iterative reconstruction algorithms. PnP replaces explicit proximal operators with denoising steps, whereas RED uses denoising residuals to define gradient-like regularization terms. The convergence guarantees and variational interpretations of these methods generally require additional assumptions on the denoiser~\citep{combettes2020lipschitz,pesquet_learning_2021,romano2017red,Reehorst2019}.
Several approaches have addressed these limitations. Gradient Step Denoising~\citep{HuraultGSD} constructs an explicit regularizer from a learnable potential, while RISP~\citep{RISP} accelerates RED through inertial updates and adaptive restarting. For MRI reconstruction, several PnP variants have been proposed, including Autotuning PnP~\citep{Shastri2020}, P$^2$nP~\citep{Hong2024}, ReSiDe~\citep{Shafique2024}, and PALADIN~\citep{Wu2025}. These methods explore adaptive denoising, reconstruction-dependent priors, and explicit variational formulations.

\subsection{Diffusion and Flow Matching}
\label{app:diffusion_fm}

Diffusion models learn score functions describing perturbed data distributions and generate samples through reverse-time stochastic dynamics~\citep{ho2020denoising,Song2019,song2021score}. Flow matching instead learns a time-dependent velocity field defining a deterministic transport between distributions~\citep{albergo2023stochastic,lipman2023flow,liu2023flow}.
For inverse problems, pretrained generative models must be combined with measurement consistency. Methods such as DPS~\citep{chung2022diffusion}, DDRM~\citep{DDRM}, and DiffPIR~\citep{Diffpir} incorporate measurement information through likelihood guidance, spectral consistency, or alternating denoising and data-fidelity updates, respectively. For MRI, Score-SDE~\citep{chung2022diffusion}, HFS-SDE~\citep{Cao2024}, and WKGM~\citep{Tu2023} exploit the structure of Fourier measurements, while MMSflow~\citep{Zhang2024}.
Despite their flexibility, these approaches often require multiple generative sampling steps, resulting in substantial computational costs.

\subsection{Deep Unrolled Networks for MRI Reconstruction}
\label{app:unrolled_mri}

Unrolled networks interpret a finite number of optimization iterations as successive trainable layers, combining learned regularization with explicit data-consistency updates~\citep{monga_algorithm_2020}. Representative MRI architectures include Variational Networks~\citep{Hammernik2017}, DeepCascade~\citep{Schlemper2017}, MoDL~\citep{Aggarwal2019}, E2E-VarNet~\citep{Sriram2020}, and PD-PCG-Net~\citep{Kim2022}. Although these methods achieve strong reconstruction performance, their training requires storing intermediate activations across network layers, leading to substantial memory requirements. Moreover, their learned updates are not necessarily derived from the minimization of a fixed explicit objective. Consequently, guarantees that these updates decrease an underlying variational objective, such as the one in~\equationref{eq:variational_reconstruction}, require additional structural assumptions~\citep{combettes2020lipschitz,pesquet_learning_2021,Chouzenoux2025}. Their computational cost can also increase in multi-coil settings when iterative solvers, such as conjugate gradients, are required for data proximal consistency as used in MoDL \citep{Aggarwal2019}.

\subsection{Deep Equilibrium Networks}

Deep Equilibrium (DEQ) models~\citep{bai_multiscale_2020,ghaoui_implicit_2020} provide an alternative to conventional deep architectures by replacing finite-depth networks with implicit models whose outputs are defined through equilibrium conditions. This formulation enables the representation of networks with effectively infinite depth while sharing parameters across iterations.
The application of DEQs to inverse problems has led to several formulations based on classical optimization algorithms~\citep{Gilton2021DEQImaging}. In particular, gradient descent (GD), proximal gradient descent, and the alternating direction method of multipliers (ADMM) can all be used to construct equilibrium operators incorporating data-fidelity terms and learned regularization.

A central aspect of DEQ models is their training through implicit differentiation, which avoids storing the intermediate iterates of the forward solver. This substantially reduces memory requirements compared with backpropagation through unrolled iterations~\citep{bai_multiscale_2020}. Several approaches have been proposed to compute the resulting gradients, ranging from Jacobian-Free Backpropagation (JFB)~\citep{JFB}, which provides an approximation based on the fixed-point structure, to more accurate implicit differentiation methods~\citep{bai2021stabilizing,amos2021optnet,blondel2022efficient,geng2022training,davy_restarted_2025,mccallum2025reversible}. Despite these advantages, the numerical accuracy and stability of the backward computation remain important considerations, particularly when the equilibrium is not accurately reached.

Another major challenge concerns the convergence of the forward iterations. Indeed, convergence is not guaranteed for arbitrary learned operators and generally requires additional structural properties, such as contractivity or monotonicity~\citep{pramanik_improved_2021}. This issue has motivated the development of equilibrium formulations with explicit regularization and convergence guarantees. In particular, ELDER~\citep{ELDER} introduces an explicit energy-based formulation together with a backtracking strategy to control the optimization steps. More recently, several approaches have investigated accelerated equilibrium iterations, including inertial methods for MRI reconstruction~\citep{Zheng2025,iDEQ}, as well as improved robustness and self-supervised training strategies~\citep{Mehta2026}.

\section{More details on \warmmethod}

\subsection{Training Algorithm for \warmmethod}
\label{app:algorithm_ramideq}

Algorithm~\ref{algo:RAMiDEQ} summarizes the training procedure of \warmmethod. It combines RAM-based initialization, inertial fixed-point iterations with adaptive restart, and implicit differentiation using jacobian-free backpropagation~\citep{JFB} to update the parameters of the learned regularizer.

\input{algo/warm_new}

\subsection{Convergence analysis of \warmmethod}
\label{app:cvanalysis}

In our framework, the pretrained RAM network~\citep{RAM} provides an initialization for \method, which subsequently refines the reconstruction by minimizing the associated variational objective
\begin{equation}
    F(x)=f(x,y)+\lambda g_\theta(x).
\end{equation}
The convergence guarantee therefore concerns the iterative optimization scheme, independently of the choice of initialization. Following the analysis in~\citep{RISP}, we consider the following regularity assumptions.

\begin{assumption}[Smoothness and second-order smoothness]
\label{ass}
For a fixed measurement $y$, the data-consistency term $f(\cdot,y)$ and the regularizer $g_\theta$ have Lipschitz-continuous gradients, with constants $L_f$ and $L_{g_\theta}$, respectively, and Lipschitz-continuous Hessians, with constants $\rho_f$ and $\rho_{g_\theta}$, respectively.
\end{assumption}

For MRI reconstruction with a linear forward operator $\mathcal{A}$ and Gaussian noise, the data-consistency term is given by
\begin{equation*}
    f(x,y)=\frac{1}{2}\|\mathcal{A}x-y\|_2^2.
\end{equation*}
Its gradient is Lipschitz-continuous, with constant $L_f=\|\mathcal{A}\|^2$, and its Hessian is constant, hence Lipschitz-continuous with $\rho_f=0$. This holds for both single-coil and multi-coil MRI operators (see Appendix~\ref{app:MRI_as_ip}). For the regularizer, $g_\theta$ is defined by the GS-Denoiser in~\equationref{eq:GSdenoiser}. The required regularity conditions can be ensured through suitable network architecture constraints and smooth activations such as Softplus; see~\citep[Appendix~G.1]{RISP} for further details. Thus, under these conditions, Assumption~\ref{ass} holds for our MRI reconstruction framework.
The following result is a direct consequence of the convergence analysis of the inertial optimization scheme in~\citep[Theorems~1--2]{RISP}.

\begin{proposition}
\label{prop:cv_method}
Under Assumption~\ref{ass}, the iterates generated by Algorithm~\ref{algo:RAMiDEQ} satisfy
\begin{equation*}
    \|\nabla F(\hat{z})\|=\mathcal{O}(n^{-4/7}),
\end{equation*}
after $n$ iterations, where $\hat{z}$ denotes the averaged iterate defined in Algorithm~\ref{algo:RAMiDEQ}. This rate improves upon the $\mathcal{O}(n^{-1/2})$ rate of vanilla gradient descent.
\end{proposition}
Proposition~\ref{prop:cv_method} guarantees that the gradient norm at the averaged iterate decreases to zero. It does not, however, establish convergence of the entire sequence of iterates to a unique fixed point. In particular, when the objective is non-convex, multiple stationary points may exist, and the result guarantees convergence toward a stationary point rather than a unique global minimizer.

The theoretical convergence rate is independent of the initialization, provided that the assumptions of the convergence result are satisfied. Consequently, using RAM as a warm-start does not modify this theoretical rate. However, in a non-convex optimization problem, the initialization can influence the trajectory of the iterates and the stationary point ultimately reached. The RAM initialization may therefore improve practical convergence and guide the optimization toward more favorable solutions. Moreover, empirical results reported in~\citep{iDEQ,RISP} show that the convergence observed in practice can be substantially faster than suggested by the theoretical rate. Our experiments in~\sectionref{subsec:singlecoil} highlight that the proposed RAM initialization further enhances this practical acceleration.

\section{Additional Implementation and Training Details}
\label{app:implementation}

\subsection{Training Strategy}
\label{app:training_strategy}

We follow the training strategy of i-DEQ~\citep{iDEQ}, initializing the network weights with those of the pretrained denoiser provided in \citep{HuraultGSD} for the single-coil experiments or with a denoiser pretrained on MRI data (see \ref{app:PnP_train} for more details). We use Jacobian-Free Backpropagation (JFB)~\citep{JFB} to compute gradients through the equilibrium equation. The reconstruction loss is the mean squared error (MSE), and optimization is performed using Adam with a learning rate of $10^{-5}$. Training runs for up to 500 epochs, with early stopping based on validation PSNR and a patience of 25 epochs. The checkpoint achieving the highest validation PSNR is retained.

The only modification to the original training procedure is the initialization of the forward equilibrium solver. For each training sample, RAM first produces an initial reconstruction
\begin{equation*}
    x_{\mathrm{RAM}}
    =
    R_{\theta_{\mathrm{RAM}}}(y,A,\sigma),
\end{equation*}
which is used to initialize the two previous iterates:
\begin{equation*}
    x^{-1}=x^0=x_{\mathrm{RAM}}.
\end{equation*}
The inertial iterations in~\equationref{eq:ideq}, including the adaptive restart mechanism, then refine this initial estimate until the equilibrium is sufficiently approximated.

This warm-start strategy is used during both training and inference. By providing a physics-informed initial estimate, RAM can initialize the solver closer to the equilibrium, potentially reducing the number of iterations required to reach a given accuracy and thereby lowering computational costs. The warm-start does not modify the equilibrium operator or the backward pass: gradients are still computed at the estimated equilibrium using JFB, while the RAM parameters remain frozen.

As in the original i-DEQ implementation~\citep{iDEQ}, equilibrium convergence is assessed using the restart-based stopping procedure described in Algorithm~\ref{algo:RAMiDEQ}. In particular, convergence is declared after a prescribed number of successive iterations without triggering a restart. A relative iterate-difference criterion,
\begin{equation*}
    \frac{\|x^{k+1}-x^k\|}{\|x^k\|}<\varepsilon,
    \qquad \varepsilon=10^{-4},
\end{equation*}
is also used to avoid unnecessary computations when the solver is already close to equilibrium.

\subsection{Hyperparameter Settings}

The hyperparameter settings used by \warmmethod, \method, and ELDER are summarised in~\tableref{table:hyperparameters_RAMideq}. For \method, the parameters are set according to \citep{iDEQ}. For ELDER, we adopt the settings described in \citep{ELDER}, with the backtracking parameters $\gamma$ and $\eta$ set as described in \citep{Hurault2022}.
Since we initialise the network weights using those of the pretrained denoiser provided in \citep{HuraultGSD}, the parameter $\sigma$ represents the initial denoising strength of the denoiser and is kept fixed throughout training. Although this parameter has a strong influence on the network initialisation, the network is subsequently trained with $\sigma$ held fixed, following \cite{iDEQ}.

\begin{table}[htbp]
\floatconts
{table:hyperparameters_RAMideq}
{\caption{Hyperparameter settings for \warmmethod, \method, and ELDER. For ELDER, the last column reports the backtracking parameters $\gamma$ and $\eta$, respectively.}}
{
    \centering
    \resizebox{\textwidth}{!}{
    \setlength{\tabcolsep}{7pt}
    \begin{tabular}{lcccccccccc}
    \toprule
    \textbf{Method} & \textbf{Coils} & \textbf{\# Train} & \textbf{Anatomy}
    & \textbf{Acceleration} & $\boldsymbol{\lambda}$ & $\boldsymbol{\sigma}$
    & $\boldsymbol{\tau}$ & $\boldsymbol{\alpha}$ & $\boldsymbol{B}$
    & $\boldsymbol{\gamma},\boldsymbol{\eta}$ \\
    \midrule
    \multirow{5}{*}{\warmmethod}
    & \multirow{5}{*}{Single-coil}
    & 500 & knee  & $\times 4$  & 0.5  & 0.02 & 0.5 & 0.2 & 50 & -- \\
    & & 500 & knee  & $\times 8$  & 0.65 & 0.03 & 0.5 & 0.2 & 40 & --  \\
    & & 100 & knee  & $\times 8$  & 0.65 & 0.0  & 0.5 & 0.2 & 40 & -- \\
    & & 500 & brain & $\times 8$  & 0.77 & 0.02 & 0.5 & 0.2 & 25 & -- \\
    & & 500 & knee  & $\times 12$ & 0.75 & 0.05 & 0.5 & 0.2 & 50 & -- \\
    \method
    & -- & -- & -- & $\times 8$ & 0.83 & 0.03 & 0.5 & 0.2 & 50 & -- \\
    ELDER
    & -- & -- & -- & $\times 8$ & 0.83 & 0.03 & 2.0 & -- & -- & $0.01,\;0.5$ \\
    \midrule
    \warmmethod & Multi-coil & 500 & knee & $\times 8$ & 0.03 & 0.04 & 1.0 & 0.2 & 50 & -- \\
    \bottomrule
    \end{tabular}
    }
}
\end{table}

\subsection{Single-coil brain MRI configuration and fine-tuning}
\label{app:fine_tuning}

Since fastMRI does not provide single-coil brain data, we derive single-coil reference images from multi-coil acquisitions using root-sum-of-squares (RSS) reconstruction. We apply the same undersampling protocol as for knee MRI and use 500 training, 10 validation, and 20 test images.

To adapt \warmmethod to brain MRI, we fine-tune the model pretrained on knee images, using the 500 brain training images. We initialize the optimization from the pretrained knee model weights, rather than training the network from scratch.
We use the Adam optimizer with $\beta_1=0.9$ and $\beta_2=0.999$. The learning rate of $10^{-5}$ is scheduled using StepLR, with a step size of 25 epochs and a decay factor of 0.5. Fine-tuning is performed for a maximum of 50 epochs, with an early-stopping patience of 10 epochs, compared with the 500 epochs and fixed learning rate used to train the model on the knee database. This procedure adapts the pretrained reconstruction model to the new anatomy while retaining the knowledge acquired during knee MRI training.

\section{More Details on Competing Methods}
\label{app:competing_methods}

\subsection{Hand-Crafted Priors}

We consider TV and wavelet regularization. Both methods solve the MRI reconstruction problem by combining a data-fidelity term with an explicit regularization term.
For both methods, the regularization parameter $\lambda$ is selected through grid search to obtain the best reconstruction performance on the validation set. We perform this hyperparameter selection independently for single-coil and multi-coil MRI reconstruction.
The selected regularization parameters are reported in~\tableref{table:hyperparameters_handcrafted}.

\begin{table}[htbp]
    \floatconts
    {table:hyperparameters_handcrafted}
    {\caption{Regularization parameters selected through grid search for TV and wavelet priors.}}
    {
        \centering
        \renewcommand{\arraystretch}{1.15}
        \setlength{\tabcolsep}{7pt}
        \begin{tabular}{lcc}
            \toprule
            \textbf{Prior} & \textbf{Coils} & $\boldsymbol{\lambda}$ \\
            \midrule
            \multirow{2}{*}{TV}
            & Single-coil & 0.05 \\
            & Multi-coil   & 0.01 \\
            \midrule
            \multirow{2}{*}{Wavelet}
            & Single-coil & 0.01 \\
            & Multi-coil   & 0.001 \\
            \bottomrule
        \end{tabular}
    }
\end{table}

\subsection{Plug-and-Play Approaches} \label{app:PnP_train}

We compare our method with RISP~\citep{RISP}, an accelerated RED approach that has been shown to improve convergence speed over conventional PnP methods. The regularization weight $\lambda$ and denoiser noise level $\sigma$ are selected through grid search.

For single-coil MRI, we initialize the denoiser with the pretrained weights provided by~\citep{HuraultGSD}. 
For multi-coil MRI, the denoiser is trained from scratch on 500 multi-coil knee MRI images for up to 1000 epochs, using Adam with a learning rate of $10^{-4}$. The learning rate is reduced by a factor of $0.5$ every 50 epochs, and early stopping is applied with a patience of 50 epochs. The noise level is sampled from the range $[0,0.1]$ during training.
The RISP hyperparameters used for the different MRI reconstruction settings are reported in~\tableref{table:hyperparameters_RISP}.

\subsection{Diffusion-Based Methods}

We consider two diffusion-based methods for inverse problems: DiffPIR~\citep{Diffpir} and DDRM~\citep{DDRM}.
DiffPIR is a plug-and-play framework that combines a pretrained diffusion prior with proximal data-consistency updates. At each reverse diffusion step, a pretrained denoiser estimates the clean image, which is subsequently refined through a proximal data-consistency step. We use the GS-Denoiser architecture~\citep{HuraultGSD} for this method.
DDRM is an unsupervised method for linear inverse problems. It exploits the singular value decomposition of the forward operator to enforce measurement consistency in the spectral domain, without requiring gradient-based likelihood guidance. We use the same GS-Denoiser architecture as for DiffPIR and our method to ensure consistency across comparisons.

DDRM uses 200 reverse diffusion steps, while DiffPIR uses 100. We evaluate DiffPIR for both single-coil and multi-coil MRI reconstruction. In contrast, DDRM is evaluated only for single-coil MRI, as its formulation relies on a singular value decomposition that is not directly applicable to the multi-coil setting. The DiffPIR hyperparameters are selected through grid search, and the selected values are reported in~\tableref{table:hyperparameters_DiffPIR}.

\begin{table}[htbp]
    \centering

    \begin{minipage}[t]{0.55\textwidth}
        \floatconts
        {table:hyperparameters_RISP}
        {\caption{RISP hyperparameter settings for single-coil and multi-coil MRI reconstruction.}}
        {
            \centering
            \renewcommand{\arraystretch}{0.9}
            \resizebox{\linewidth}{!}{
                \begin{tabular}{lccccc c}
                    \toprule
                    \textbf{Coils} & \textbf{Acceleration} & $\boldsymbol{\lambda}$ &
                    $\boldsymbol{\sigma}$ & $\boldsymbol{\tau}$ & $\boldsymbol{\alpha}$ & $\boldsymbol{B}$ \\
                    \midrule
                    \multirow{3}{*}{Single-coil}
                    & $\times 4$  & 0.17 & 0.02 & 0.5 & 0.2 & 100 \\
                    & $\times 8$  & 0.77 & 0.02 & 0.5 & 0.2 & 100 \\
                    & $\times 12$ & 0.77 & 0.05 & 0.5 & 0.2 & 100 \\
                    \midrule
                    Multi-coil
                    & $\times 8$  & 1.00 & 0.05 & 0.5 & 0.2 & 100 \\
                    \bottomrule
                \end{tabular}
            }
        }
    \end{minipage}
    \hfill
    \begin{minipage}[t]{0.43\textwidth}
        \floatconts
        {table:hyperparameters_DiffPIR}
        {\caption{DiffPIR hyperparameter settings for single-coil and multi-coil MRI reconstruction.}}
        {
            \centering
            \begin{tabular}{lccc}
                \toprule
                \textbf{Coils} & $\boldsymbol{\lambda}$ & $\boldsymbol{\zeta}$ & $\boldsymbol{N}$ \\
                \midrule
                Single-coil & 3.0 & 1.0 & 100 \\
                Multi-coil   & 3.0 & 0.2 & 100 \\
                \bottomrule
            \end{tabular}
        }
    \end{minipage}
\end{table}

\subsection{Unrolled Models for MRI Reconstruction}
\label{app:unrolling_MRI}

We evaluate two unrolled architectures for MRI reconstruction: MoDL~\citep{Aggarwal2019} and VarNet~\citep{Sriram2020}. Both models use six iterations, with network parameters shared across iterations and the step size learned during training.
For multi-coil MRI, we replace the proximal data-consistency operator in MoDL with a gradient descent step on the data-fidelity term. Indeed, the proximal operator generally has no closed-form solution in the multi-coil setting and would require an additional iterative solver, such as conjugate gradients, at each unrolled iteration. This substitution avoids the resulting nested optimization loops.

We use DRUNet as the backbone of the learned regularization network to ensure consistency with the other experiments while limiting the memory requirements during training. For MoDL, we initialize the network with pretrained denoising weights from DeepInverse~\citep{tachella2025deepinverse}. For VarNet, we use random initialization, which yielded better empirical performance.
For single-coil MRI, both models are trained using the MSE loss and Adam with a learning rate of $10^{-5}$. Training runs for up to 500 epochs, with early stopping based on validation performance and a patience of 25 epochs.
For multi-coil MRI, the models are trained from scratch using Adam with a learning rate of $10^{-4}$. Training runs for up to 1000 epochs, with early stopping based on validation performance and a patience of 100 epochs. No learning-rate scheduler is used.

In both single-coil and multi-coil experiments, we observe relatively early overfitting, with validation performance starting to stagnate after approximately 25 epochs. This issue could potentially be mitigated by using architectures better suited to MRI reconstruction. However, we deliberately retain the same architecture to ensure a fair comparison with the other approaches. Increasing the size of the training dataset could also help, although the limited availability of medical imaging data makes substantial increases difficult to achieve. These observations highlight a practical limitation of unrolled networks, whose performance may be particularly sensitive to the amount of available training data.

\section{Additional Results}
\subsection{Statistical Significance of the Reconstruction Performance} \label{app:stats}

To assess the statistical significance of the reconstruction performance, we perform pairwise comparisons between all evaluated methods using the Wilcoxon signed-rank test. Since all methods are evaluated on the same test images, this non-parametric test accounts for the paired nature of the reconstruction results. We conduct two-sided tests on the per-image PSNR and SSIM values and apply the Holm correction to account for multiple comparisons.

In tables~\ref{tab:statistical_comparison} and~\ref{tab:multi_statistical_comparison}, the upper triangular part reports the mean pairwise differences in PSNR, while the lower triangular part reports the corresponding differences in SSIM. Each entry is computed as the average score of the row method minus that of the column method. Positive values therefore indicate better performance for the row method. The cell shading encodes the corresponding Holm-adjusted p-values: light green indicates statistically significant differences ($p < 0.05$), medium green indicates marginally significant differences ($0.05 \leq p < 0.1$), and dark green indicates non-significant differences ($p \geq 0.1$).

\paragraph{Single-coil MRI.} As reported in~\tableref{tab:statistical_comparison}, \warmmethod  achieves better reconstruction performance than all competing approaches in terms of both PSNR and SSIM, and every comparison between our method and a competitor is statistically significant (Holm-adjusted $p < 0.05$). These results provide statistical evidence that the improvements achieved by \warmmethod are consistent across the test images and are unlikely to be explained by random variations in the evaluated samples.

\input{tables/PSNR_SSIM}

\paragraph{Multi-coil MRI.} The results reported in~\tableref{tab:multi_statistical_comparison} again show that \warmmethod achieves higher PSNR than all competing approaches, with all differences statistically significant (Holm-adjusted $p < 0.05$). Regarding SSIM, \warmmethod also significantly outperforms all competing methods except MoDL, for which the observed difference is not statistically significant. This indicates that the PSNR improvements generalize consistently to the multi-coil setting, while only the SSIM advantage over MoDL cannot be established statistically.

\input{tables/multi_PSNR_SSIM}

\subsection{Energy Minimization}
\label{app:energy}

To assess the energy minimization behavior of the different reconstruction methods as defined in Eq.~\ref{eq:variational_reconstruction}, we track the evolution of their respective objective functions over inference time for single-coil MRI at an acceleration factor of $8\times$. For each method, the energy is normalized as
\begin{equation}
    \frac{E(t)-E_{\min}}{E_{\max}-E_{\min}},
\end{equation}
where $E(t)$ denotes the energy at time $t$, and $E_{\min}$ and $E_{\max}$ are respectively the minimum and maximum energy values observed during the reconstruction. This normalization allows us to compare the relative energy reduction across methods, despite differences in the scales of their objective functions.

As shown in~\figureref{fig:energy_vs_time}, all DEQ- and PnP-based methods progressively decrease their respective energies, indicating that their iterative updates effectively minimize the associated objectives. The occasional peaks observed in the curves correspond to adaptive restart events. At these points, the inertial term is reset, allowing momentum to build up again in subsequent iterations. This mechanism can temporarily increase the energy, but helps prevent excessive inertial acceleration and promotes more stable optimization.
Notably, \warmmethod reduces its energy more rapidly than the other compared methods, reaching lower normalized energy values in less inference time. This observation supports the effectiveness of the RAM initialization in accelerating the energy minimization process, in addition to improving reconstruction quality.

\begin{figure}[htbp]
    \floatconts
    {fig:energy_vs_time}
    {\caption{
        Evolution of the normalized variational energy over inference time
        for single-coil MRI at an acceleration factor of $8\times$.
        \warmmethod achieves faster energy minimization
        than the other methods.
    }}
    {
        \centering
        \includegraphics[width=0.55\textwidth]{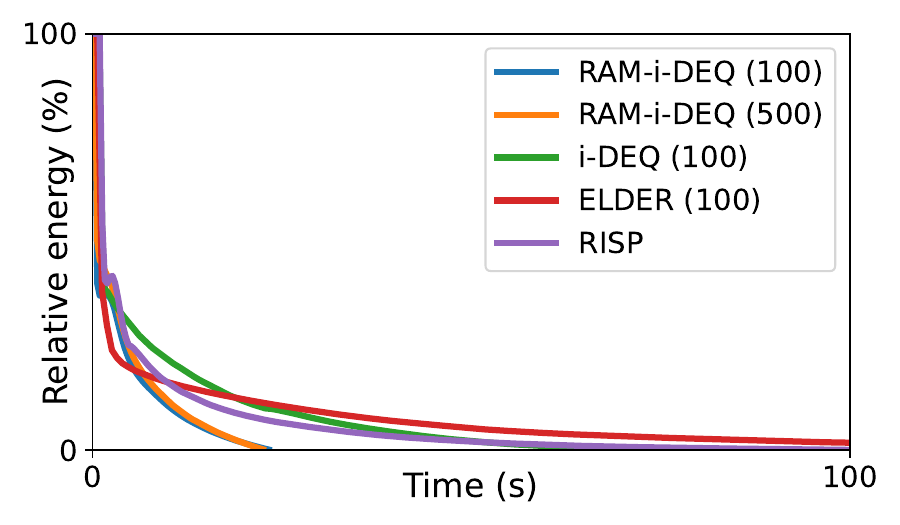}
    }
\end{figure}

\subsection{Additional Results for section \ref{subsubsec:mask}} \label{app:visual_acc_single}

Figure~\figureref{fig:acc_mri_412} shows representative reconstructions obtained at acceleration factors of $\times 4$ and $\times 12$, respectively, using \warmmethod and MoDL models trained at acceleration factors of $\times 4$, $\times 8$, and $\times 12$.

At an acceleration factor of $\times 4$, \warmmethod produces high-quality reconstructions across all training acceleration factors, with fine details well preserved. In comparison, MoDL tends to produce slightly smoother images, with some loss of fine details. Notably, even the worst-performing \warmmethod configuration provides a better reconstruction than the best-performing MoDL configuration.

At an acceleration factor of $\times 12$, reconstruction becomes more challenging for both methods. The MoDL model trained at $\times 4$ produces visible artifacts, which are mitigated by \warmmethod trained at the same acceleration factor. Overall, \warmmethod provides visually better reconstructions across the different training acceleration factors. In particular, the configurations trained at $\times 8$ and $\times 12$ yield better results than the best-performing MoDL configuration, illustrating the robustness of \warmmethod to changes in the undersampling rate.

These qualitative observations are supported by the quantitative results in~\tableref{tab:perf_acc}. At $\times 4$, all three \warmmethod configurations outperform the best MoDL result, achieving PSNR values of 30.08~dB, 30.07~dB, and 29.96~dB, compared with 29.78~dB for MoDL. At $\times 8$, all three configurations also outperform the other methods, with PSNR values of 28.44~dB, 28.56~dB, and 28.42~dB for training acceleration factors of $\times 4$, $\times 8$, and $\times 12$, respectively. At $\times 12$, \warmmethod trained at $\times 12$ achieves the highest PSNR (27.35~dB), followed by the model trained at $\times 8$ (27.25~dB). Both outperform the best MoDL result (26.92~dB), while the model trained at $\times 4$ achieves a comparable PSNR of 26.92~dB. Overall, these results show that \warmmethod maintains high reconstruction quality across acceleration factors, including when the testing factor differs from the training factor.

\input{pics/acc/fig_acc_412}
\input{tables/table_perf_accelerations}

\subsection{Additional Results for section \ref{sec:brain_transfer}}
\label{app:visual_brain_single}

We compare brain MRI reconstructions at an acceleration factor of $\times 8$. MoDL and \warmmethod are evaluated using models trained on both knee and brain images, while for RISP we report the model trained on knee images. RAM is included as a generic pretrained baseline. As shown in~\figureref{fig:brain_mri}, \warmmethod fine-tuned on brain images achieves the best reconstruction quality on the representative test image (35.66~dB PSNR and 0.93 SSIM). Notably, the model trained on knee images also achieves competitive performance (34.44~dB), illustrating the ability of \warmmethod to generalize across anatomical domains.

These observations are consistent with the quantitative results reported in~\tableref{tab:perf_brain}, which show that \warmmethod achieves the highest average reconstruction quality across the brain test set when trained directly on brain images (35.46~dB PSNR and 0.92 SSIM). Fine-tuning the knee-trained model on brain images yields comparable performance (35.32~dB and 0.92 SSIM), while direct transfer from knee MRI achieves 34.30~dB and 0.91 SSIM, close to the generic RAM baseline (34.47~dB and 0.91 SSIM). These results demonstrate that \warmmethod retains strong cross-anatomy generalization while benefiting from fine-tuning on the target anatomy.

\input{pics/brain/figure_brain}
\input{tables/table_perf_brain}

\subsection{Qualitative Multi-Coil Reconstruction Results}
\label{app:multicoil_qualitative}

\figureref{fig:results_multimri} presents a qualitative comparison of multi-coil MRI reconstructions on a representative knee image at an acceleration factor of $8\times$. Compared with the zero-filled reconstruction, all learning-based methods recover substantially more image detail. Among the considered methods, \warmmethod achieves the highest PSNR (33.25~dB), while maintaining an SSIM of 0.83. The zoomed-in regions further illustrate the reconstruction quality and the preservation of fine structural details.

\input{pics/multi/figures}

\subsection{Multi-Coil Generalization Across Anatomies and Acceleration Factors}
\label{app:multicoil_generalization}

We further investigate the robustness of \warmmethod to distribution shifts in the multi-coil setting, considering changes in anatomy and acceleration factor between training and testing. Following the experimental protocols used for single-coil MRI (Sections~\ref{subsubsec:mask} and~\ref{sec:brain_transfer}), we evaluate models trained on 500 knee images under different testing conditions.

\tableref{tab:multicoil_paradigms} reports the reconstruction performance across anatomical domains and acceleration factors. \warmmethod achieves the best PSNR and SSIM on the brain test set when trained on knee images, demonstrating strong cross-anatomy generalization without fine-tuning. Fine-tuning on brain data further improves performance, yielding results close to those obtained when training directly on brain images. These results indicate that the proposed warm-start strategy generalizes effectively across anatomical domains in the multi-coil setting.

\begin{table}[htbp]
    \floatconts
    {tab:multicoil_paradigms}
    {\caption{Multi-coil reconstruction results across different anatomical domains and acceleration factors when trained on 500 knee images. \warmmethod achieves the best generalization performance across anatomical domains, with the highest PSNR and SSIM values on the brain test set.}}
    {
        \centering
        \input{tables/multi_changes}
    }
\end{table}

\newpage

\section*{Reproducibility Checklist}

\begin{itemize}

    \item \textbf{Is the reproducibility of the work addressed?} \textbf{Yes}

    Detail in the main body of the paper the publicly available materials associated with the submission. Is the code publicly available to facilitate the reproduction of the results? Are there publicly available datasets that can be used to train a similar model? Are the trained model weights publicly available?

    The code and pretrained model weights will be made publicly available in a GitHub repository upon acceptance. The repository link will be added to the description of the numerical experiments in~\sectionref{sec:numerical_exp}. The training and evaluation procedures, together with the hyperparameter settings, are detailed in the paper. Due to its large size, the dataset will not be included in the repository but can be downloaded from the publicly available fastMRI dataset~\citep{knoll2020fastmri}.

    \item \textbf{Is the code publicly available?} \textbf{Yes}

    Do property rights allow the authors to make their code publicly available? If so, include a link to the repository that stores the code used for the project. For code sharing, the most common option is a public Git repository, for instance on GitHub. If storing large trained models is an issue, Zenodo, AWS, OneDrive, Google Drive, Dropbox, Hugging Face, etc. are popular choices. Details about how to access the code should be contained in the main body of the paper, and not only in the paper submission form. The repository should be available long-term.

    The complete source code used for the experiments will be released in a public GitHub repository upon acceptance. The repository link will be provided in the main body of the paper, in~\sectionref{sec:numerical_exp}, to ensure easy access to the implementation and facilitate the reproduction of the reported results.

    \item \textbf{Are public datasets used?} \textbf{Yes}

    Address here, if the dataset was collected for the project and is not made publicly available. If the training dataset is private, aim to evaluate on public datasets for comparability. Alternatively, mention if there are similar publicly available datasets for reference. If possible, cite the dataset as any other paper (most of them have an associated publication), not only linking to it in a footnote.

    We use the publicly available fastMRI dataset~\citep{knoll2020fastmri}. Due to its large size, the dataset will not be redistributed within the code repository. Instead, instructions for downloading and preparing the data will be provided.

    \item \textbf{Repository: Are the required package dependencies listed?} \textbf{Yes}

    The packages that have been used to achieve the reported results, and their version numbers. Without exact version numbers, the repositories become more difficult to use and therefore lose their value over time.

    All required Python dependencies and their corresponding versions are listed in the \texttt{requirements.txt} file included in the repository.

    \item \textbf{Repository: Is the code for model training available?} \textbf{Yes}

    Code for building the model with the exact same hyperparameters and loss functions as reported in the paper, together with the training method.

    The repository will include the code required to train the proposed models. The hyperparameters, loss functions, and training procedures are detailed in the paper, allowing the reported experiments to be reproduced using the provided implementation.

    \item \textbf{Repository: Is the code for model evaluation available?} \textbf{Yes}

    Code for evaluating the trained model with the metrics presented in the paper.

    The repository will include the evaluation code used to reproduce the reported results, including the computation of the reconstruction metrics presented in the paper.

    \item \textbf{Repository: Is the presented trained model available?} \textbf{Yes}

    If the trained model can be made publicly available, include the trained weights in the repository. Common formats are \texttt{.pt} for PyTorch, \texttt{.h5} for TensorFlow, \texttt{.pb} for TensorFlow frozen graphs, or \texttt{.onnx} as an open format.

    The trained model weights will be provided in the repository in PyTorch \texttt{.pth} format, together with instructions for loading and using the pretrained models.

    \item \textbf{Repository: Is there documentation for the available material?} \textbf{Yes}

    A thorough and detailed description of the repository can be a major help for the interested reader to fully understand the code. Aim to describe the methods in a similar way as in the main body of the paper for coherence.

    The repository will include a README file describing its structure, installation requirements, and instructions for reproducing the experiments. It will also provide the commands needed to train and evaluate the main models, together with usage examples for the pretrained models.

    \item \textbf{Repository: Is there licensing for the available material?} \textbf{Yes}

    A detailed description on how the shared material can be used for research and commercial purposes.

    The repository will include a license specifying the terms under which the source code can be used, modified, and redistributed. We intend to use the MIT License, permitting both research and commercial use, subject to its terms.

\end{itemize}

%% file: algo/warm_new.tex
\begin{algorithm2e}
\caption{\warmmethod}
\label{algo:RAMiDEQ}
\DontPrintSemicolon
\LinesNumbered

\KwIn{Dataset $(Y,X^\star)$, $n_{ep},K\in\mathbb{N}$,
$\lambda,\tau>0$, $\alpha\in(0,1)$, $B>0$}

$\nabla_\Theta\mathcal{L}\gets 0$\;

\For{$n\gets 0$ \KwTo $n_{ep}-1$}{

    \tcp*[l]{Forward path: training epoch}

    \ForEach{$(y,x^\star)\in(Y,X^\star)$}{

        \tcp*[l]{Initialization with RAM}
        $x^0\gets\mathrm{RAM}(y)$,
        $\quad x^{-1}\gets x^0$\;

        \tcp*[l]{\method fixed-point iterations}
        $k\gets 0$\;

        \While{$k\leq K$}{

            $z^k\gets x^k+(1-\alpha)(x^k-x^{k-1})$\;

            $x^{k+1}\gets z^k-\tau\left(
            \nabla f(z^k,y)+
            \lambda\nabla g_\theta(z^k)
            \right)$
            \tcp*[r]{Inertial step}

            $k\gets k+1$\;

            \If{$k\displaystyle\sum_{i=0}^{k-1}
            \|x^{i+1}-x^i\|^2>B^2$}{

                $x^{-1},x^0\gets x^k$,
                $\quad k\gets 0$
                \tcp*[r]{Restart}
            }
        }

        $K_0\gets
        \displaystyle\arg\min_{\lfloor K/2\rfloor<k<K-1}
        \|x^{k+1}-x^k\|$
        \tcp*[r]{Averaging}

        $\displaystyle
        \hat{x}\gets
        \frac{1}{K_0+1}\sum_{k=0}^{K_0}z^k
        $\;

        \tcp*[l]{Implicit differentiation}
        $\nabla_\Theta\mathcal{L}\gets
        \nabla_\Theta\mathcal{L}
        +
        JFB\left(
        \mathcal{L},
        T_\Theta^{\mathrm{\method}},
        \hat{x},
        x^\star
        \right)$\;
    }

    $\Theta\gets
    \operatorname{Adam}
    \left(\Theta,\nabla_\Theta\mathcal{L}\right)$\ \tcp*[r]{Backward path}
}
\end{algorithm2e}

%% file: tables/PSNR_SSIM.tex
\begin{table*}[htbp]
    \floatconts
    {tab:statistical_comparison}
    {\caption{Pairwise statistical comparison of reconstruction performance for single-coil MRI at an acceleration factor of $\times 8$, in terms of SSIM (upper triangle) and PSNR (lower triangle). Each entry reports the mean pairwise difference (row method minus column method). Cell shading encodes the corresponding Holm-adjusted p-value from a two-sided paired Wilcoxon signed-rank test: light gray indicates statistically significant differences ($p < 0.05$), medium gray indicates marginally significant differences ($0.05 \leq p < 0.1$), and dark gray indicates non-significant differences ($p \geq 0.1$).}}
    {
        \centering
        \setlength{\tabcolsep}{4pt}
        \renewcommand{\arraystretch}{0.9}
        \resizebox{\textwidth}{!}{
        \begin{tabular}{lcccccccccccc}
        \toprule
        & TV & Wavelet & RAM & RISP & DiffPIR & DDRM & MoDL & VarNet & ELDER & i-DEQ & RAM-i-DEQ (100) & RAM-i-DEQ (500) \\
        \midrule
        TV
        & --
        & \cellcolor{siglight}-0.0602
        & \cellcolor{siglight}-0.1756
        & \cellcolor{siglight}-0.1239
        & \cellcolor{siglight}-0.1480
        & \cellcolor{siglight}-0.1507
        & \cellcolor{siglight}-0.1838
        & \cellcolor{siglight}-0.1757
        & \cellcolor{siglight}-0.1841
        & \cellcolor{siglight}-0.1886
        & \cellcolor{siglight}-0.1932
        & \cellcolor{siglight}-0.1952 \\

        Wavelet
        & \cellcolor{siglight}-1.131
        & --
        & \cellcolor{siglight}-0.1153
        & \cellcolor{siglight}-0.0637
        & \cellcolor{siglight}-0.0877
        & \cellcolor{siglight}-0.0905
        & \cellcolor{siglight}-0.1236
        & \cellcolor{siglight}-0.1155
        & \cellcolor{siglight}-0.1239
        & \cellcolor{siglight}-0.1284
        & \cellcolor{siglight}-0.1330
        & \cellcolor{siglight}-0.1349 \\

        RAM
        & \cellcolor{siglight}+2.739
        & \cellcolor{siglight}+3.870
        & --
        & \cellcolor{siglight}+0.0517
        & \cellcolor{siglight}+0.0276
        & \cellcolor{siglight}+0.0249
        & \cellcolor{sigmedium}-0.0082
        & \cellcolor{sigdark}\color{white}-0.0002
        & \cellcolor{siglight}-0.0085
        & \cellcolor{siglight}-0.0130
        & \cellcolor{siglight}-0.0176
        & \cellcolor{siglight}-0.0196 \\

        RISP
        & \cellcolor{siglight}+2.413
        & \cellcolor{siglight}+3.544
        & \cellcolor{siglight}-0.326
        & --
        & \cellcolor{siglight}-0.0241
        & \cellcolor{siglight}-0.0268
        & \cellcolor{siglight}-0.0599
        & \cellcolor{siglight}-0.0518
        & \cellcolor{siglight}-0.0602
        & \cellcolor{siglight}-0.0647
        & \cellcolor{siglight}-0.0693
        & \cellcolor{siglight}-0.0712 \\

        DiffPIR
        & \cellcolor{siglight}+2.406
        & \cellcolor{siglight}+3.537
        & \cellcolor{siglight}-0.332
        & \cellcolor{sigdark}\color{white}-0.007
        & --
        & \cellcolor{siglight}-0.0027
        & \cellcolor{siglight}-0.0358
        & \cellcolor{siglight}-0.0278
        & \cellcolor{siglight}-0.0361
        & \cellcolor{siglight}-0.0406
        & \cellcolor{siglight}-0.0452
        & \cellcolor{siglight}-0.0472 \\

        DDRM
        & \cellcolor{siglight}+2.563
        & \cellcolor{siglight}+3.694
        & \cellcolor{siglight}-0.175
        & \cellcolor{sigdark}\color{white}+0.150
        & \cellcolor{siglight}+0.157
        & --
        & \cellcolor{siglight}-0.0331
        & \cellcolor{siglight}-0.0250
        & \cellcolor{siglight}-0.0334
        & \cellcolor{siglight}-0.0379
        & \cellcolor{siglight}-0.0425
        & \cellcolor{siglight}-0.0445 \\

        MoDL
        & \cellcolor{siglight}+2.633
        & \cellcolor{siglight}+3.764
        & \cellcolor{sigdark}\color{white}-0.105
        & \cellcolor{sigdark}\color{white}+0.220
        & \cellcolor{sigdark}\color{white}+0.227
        & \cellcolor{sigdark}\color{white}+0.070
        & --
        & \cellcolor{siglight}+0.0081
        & \cellcolor{sigdark}\color{white}-0.0003
        & \cellcolor{siglight}-0.0048
        & \cellcolor{siglight}-0.0094
        & \cellcolor{siglight}-0.0114 \\

        VarNet
        & \cellcolor{siglight}+2.267
        & \cellcolor{siglight}+3.398
        & \cellcolor{siglight}-0.472
        & \cellcolor{sigdark}\color{white}-0.146
        & \cellcolor{sigdark}\color{white}-0.140
        & \cellcolor{sigdark}\color{white}-0.296
        & \cellcolor{siglight}-0.367
        & --
        & \cellcolor{siglight}-0.0084
        & \cellcolor{siglight}-0.0128
        & \cellcolor{siglight}-0.0174
        & \cellcolor{siglight}-0.0194 \\

        ELDER
        & \cellcolor{siglight}+2.955
        & \cellcolor{siglight}+4.086
        & \cellcolor{siglight}+0.217
        & \cellcolor{siglight}+0.542
        & \cellcolor{siglight}+0.549
        & \cellcolor{siglight}+0.392
        & \cellcolor{siglight}+0.322
        & \cellcolor{siglight}+0.688
        & --
        & \cellcolor{siglight}-0.0045
        & \cellcolor{siglight}-0.0091
        & \cellcolor{siglight}-0.0111 \\

        i-DEQ
        & \cellcolor{siglight}+2.945
        & \cellcolor{siglight}+4.076
        & \cellcolor{siglight}+0.206
        & \cellcolor{siglight}+0.532
        & \cellcolor{siglight}+0.539
        & \cellcolor{siglight}+0.382
        & \cellcolor{siglight}+0.312
        & \cellcolor{siglight}+0.678
        & \cellcolor{sigdark}\color{white}-0.010
        & --
        & \cellcolor{siglight}-0.0046
        & \cellcolor{siglight}-0.0066 \\

        RAM-i-DEQ (100)
        & \cellcolor{siglight}+3.17
        & \cellcolor{siglight}+4.30
        & \cellcolor{siglight}+0.43
        & \cellcolor{siglight}+0.56
        & \cellcolor{siglight}+0.79
        & \cellcolor{siglight}+0.60
        & \cellcolor{siglight}+0.54
        & \cellcolor{siglight}+0.90
        & \cellcolor{siglight}+0.21
        & \cellcolor{siglight}+0.22
        & --
        & \cellcolor{siglight}-0.01 \\

        RAM-i-DEQ (500)
        & \cellcolor{siglight}+3.23
        & \cellcolor{siglight}+4.36
        & \cellcolor{siglight}+0.49
        & \cellcolor{siglight}+0.62
        & \cellcolor{siglight}+0.85
        & \cellcolor{siglight}+0.66
        & \cellcolor{siglight}+0.60
        & \cellcolor{siglight}+0.96
        & \cellcolor{siglight}+0.27
        & \cellcolor{siglight}+0.28
        & \cellcolor{siglight}+0.06
        & -- \\
        \bottomrule
        \end{tabular}
        }
    }
\end{table*}

%% file: tables/multi_PSNR_SSIM.tex
\begin{table*}[htbp]
\floatconts
{tab:multi_statistical_comparison}
{\caption{Pairwise statistical comparison of reconstruction performance for multi-coil MRI in terms of PSNR (upper triangle) and SSIM (lower triangle). Each entry reports the mean pairwise difference (row method minus column method). Cell shading encodes the corresponding Holm-adjusted p-value from a two-sided paired Wilcoxon signed-rank test: light gray indicates statistically significant differences ($p < 0.05$), medium gray indicates a trend towards significance ($0.05 \leq p < 0.1$), and dark gray indicates non-significant differences ($p \geq 0.1$).}}
{
\centering
\setlength{\tabcolsep}{4pt}
\renewcommand{\arraystretch}{0.9}
\resizebox{\textwidth}{!}{
\begin{tabular}{lccccccc}
\toprule
 & TV & Wavelet & RAM & RISP & DiffPIR & MoDL & RAM-i-DEQ \\
\midrule
TV
& --
& \cellcolor{siglight}-0.690
& \cellcolor{siglight}-0.410
& \cellcolor{sigmedium}-0.508
& \cellcolor{siglight}+1.473
& \cellcolor{siglight}-2.822
& \cellcolor{siglight}-3.201 \\

Wavelet
& \cellcolor{siglight}+0.0387
& --
& \cellcolor{sigdark}\color{white}+0.279
& \cellcolor{sigdark}\color{white}+0.182
& \cellcolor{siglight}+2.163
& \cellcolor{siglight}-2.132
& \cellcolor{siglight}-2.511 \\

RAM
& \cellcolor{siglight}+0.0282
& \cellcolor{sigdark}\color{white}-0.0105
& --
& \cellcolor{sigdark}\color{white}-0.098
& \cellcolor{siglight}+1.883
& \cellcolor{siglight}-2.412
& \cellcolor{siglight}-2.791 \\

RISP
& \cellcolor{sigdark}\color{white}+0.0034
& \cellcolor{siglight}-0.0353
& \cellcolor{siglight}-0.0248
& --
& \cellcolor{siglight}+1.981
& \cellcolor{siglight}-2.314
& \cellcolor{siglight}-2.693 \\

DiffPIR
& \cellcolor{sigdark}\color{white}-0.0148
& \cellcolor{siglight}-0.0534
& \cellcolor{siglight}-0.0429
& \cellcolor{sigdark}\color{white}-0.0182
& --
& \cellcolor{siglight}-4.295
& \cellcolor{siglight}-4.674 \\

MoDL
& \cellcolor{siglight}+0.0937
& \cellcolor{siglight}+0.0551
& \cellcolor{siglight}+0.0656
& \cellcolor{siglight}+0.0903
& \cellcolor{siglight}+0.1085
& --
& \cellcolor{siglight}-0.379 \\

RAM-i-DEQ
& \cellcolor{siglight}+0.0948
& \cellcolor{siglight}+0.0561
& \cellcolor{siglight}+0.0666
& \cellcolor{siglight}+0.0914
& \cellcolor{siglight}+0.1095
& \cellcolor{sigdark}\color{white}+0.0010
& -- \\
\bottomrule
\end{tabular}
}
}
\end{table*}

%% file: pics/acc/fig_acc_412.tex
\begin{figure}[htbp]
\centering

\textbf{Test Acceleration: 4}
\begin{tabular}{@{}c@{\hskip 1mm}c@{\hskip 1mm}c@{\hskip 1mm}c@{}}
\begin{tikzpicture}[spy using outlines={rectangle, orange, magnification=1.5, size=1.5cm}]
\node (img) {\includegraphics[width=0.21\linewidth, trim=0.8cm 0.5cm 0.8cm 1cm, clip]{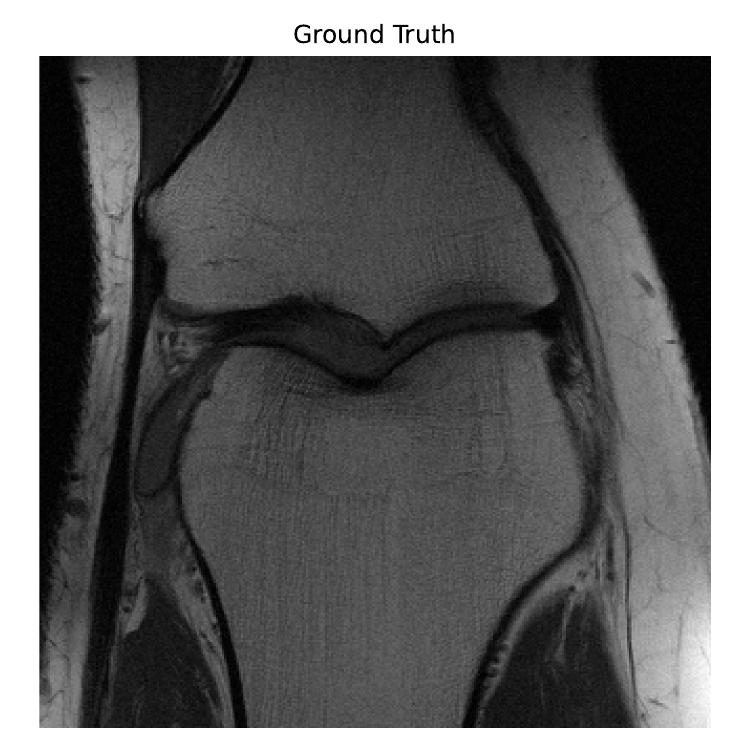}};
\spy on ($(img.center)+(-0.9,-0.75)$)
    in node [anchor=south east] at ($(img.south east)+(-0.05,0.05)$);
\end{tikzpicture}
&
\begin{tikzpicture}[spy using outlines={rectangle, orange, magnification=1.5, size=1.5cm}]
\node (img) {\includegraphics[width=0.21\linewidth, trim=1cm 0.5cm 1cm 1.5cm, clip]{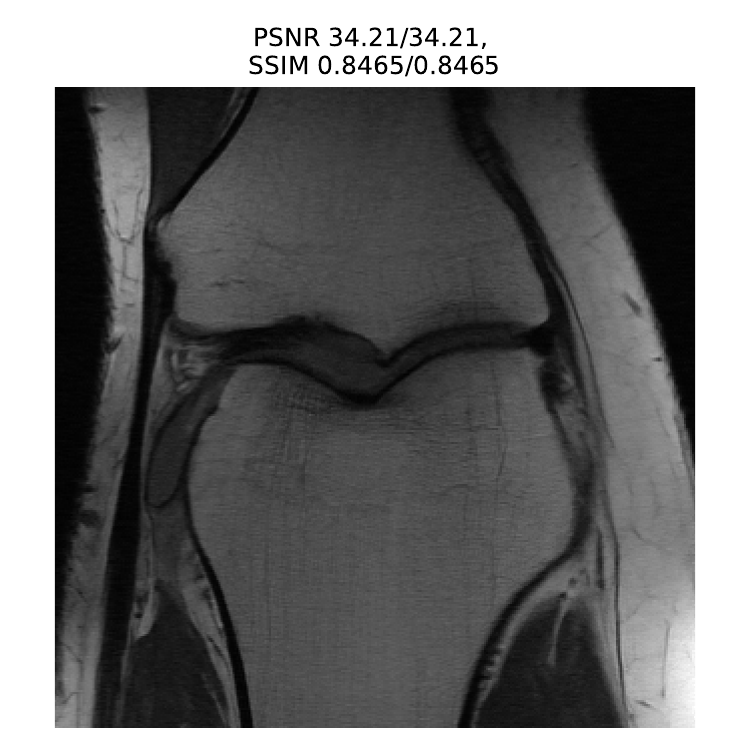}};
\spy on ($(img.center)+(-0.9,-0.75)$)
    in node [anchor=south east] at ($(img.south east)+(-0.05,0.05)$);
\end{tikzpicture}
&
\begin{tikzpicture}[spy using outlines={rectangle, orange, magnification=1.5, size=1.5cm}]
\node (img) {\includegraphics[width=0.21\linewidth, trim=1cm 0.5cm 1cm 1.5cm, clip]{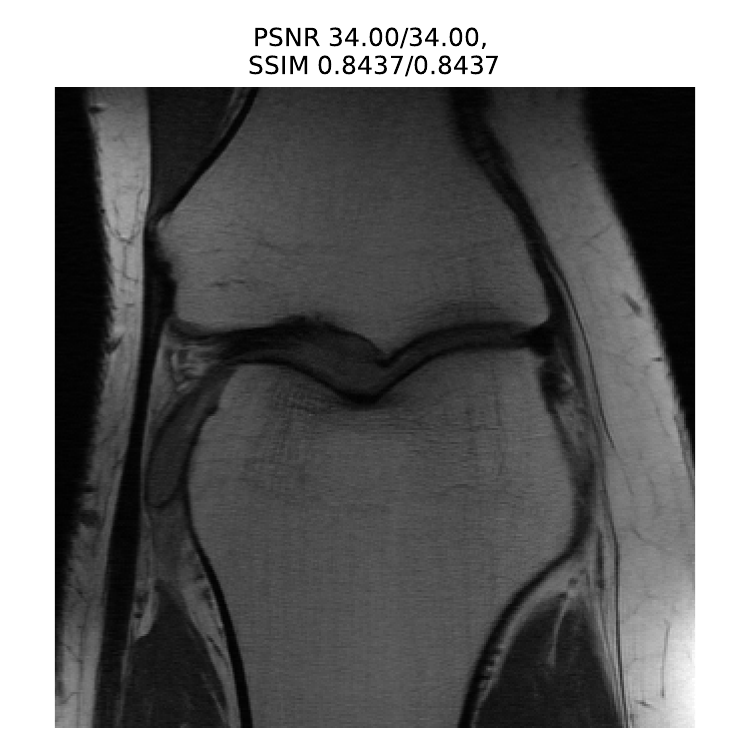}};
\spy on ($(img.center)+(-0.9,-0.75)$)
    in node [anchor=south east] at ($(img.south east)+(-0.05,0.05)$);
\end{tikzpicture}
&
\begin{tikzpicture}[spy using outlines={rectangle, orange, magnification=1.5, size=1.5cm}]
\node (img) {\includegraphics[width=0.21\linewidth, trim=1cm 0.5cm 1cm 1.5cm, clip]{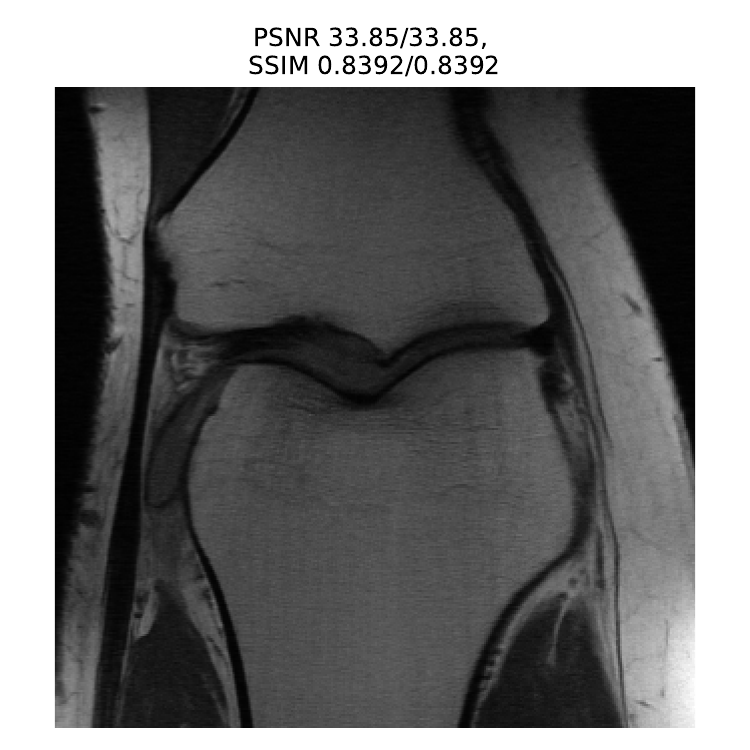}};
\spy on ($(img.center)+(-0.9,-0.75)$)
    in node [anchor=south east] at ($(img.south east)+(-0.05,0.05)$);
\end{tikzpicture}

\\
 Ground Truth &  \warmmethod 4&  \warmmethod 8 &  \warmmethod 12 \\
PSNR/SSIM & 34.20/0.85  & 34.12/0.84& 33.85/0.84 \\

\begin{tikzpicture}[spy using outlines={rectangle, orange, magnification=1.5, size=1.5cm}]
\node (img) {\includegraphics[width=0.21\linewidth, trim=1.3cm 0.5cm 1.3cm 2cm, clip]{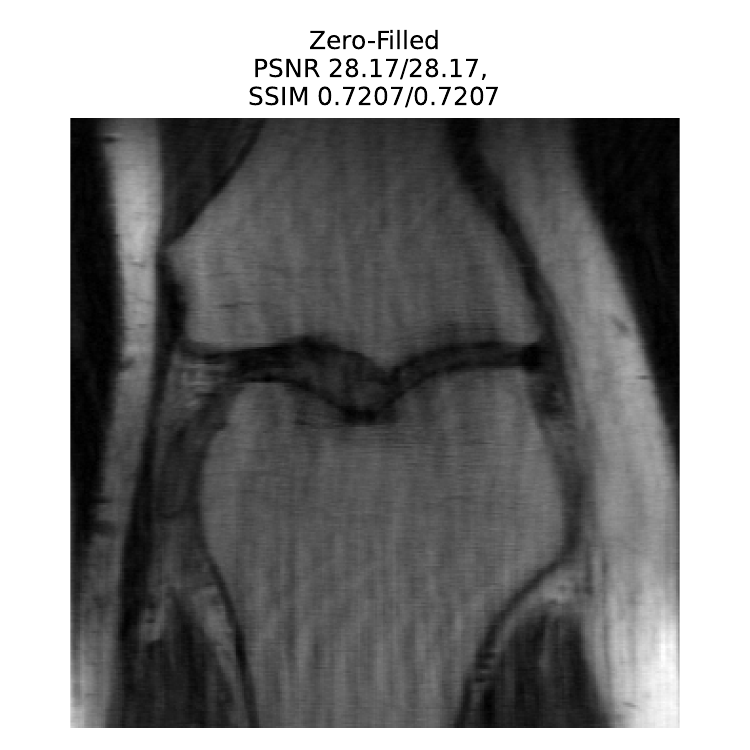}};
\spy on ($(img.center)+(-0.9,-0.75)$)
    in node [anchor=south east] at ($(img.south east)+(-0.05,0.05)$);
\end{tikzpicture}
&
\begin{tikzpicture}[spy using outlines={rectangle, orange, magnification=1.5, size=1.5cm}]
\node (img) {\includegraphics[width=0.21\linewidth, trim=0.8cm 0.5cm 0.8cm 1cm, clip]{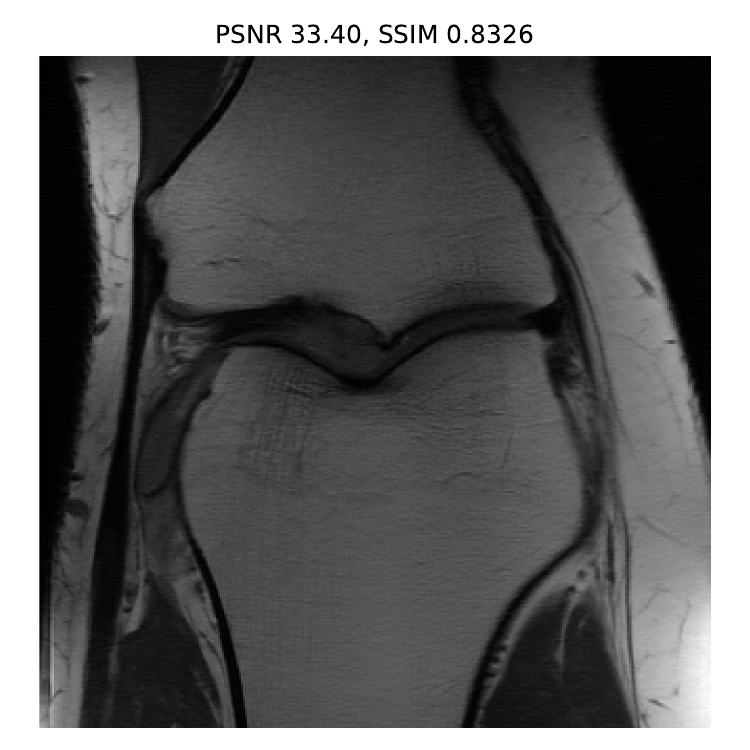}};
\spy on ($(img.center)+(-0.9,-0.75)$)
    in node [anchor=south east] at ($(img.south east)+(-0.05,0.05)$);
\end{tikzpicture}
&
\begin{tikzpicture}[spy using outlines={rectangle, orange, magnification=1.5, size=1.5cm}]
\node (img) {\includegraphics[width=0.21\linewidth, trim=0.8cm 0.5cm 0.8cm 1cm, clip]{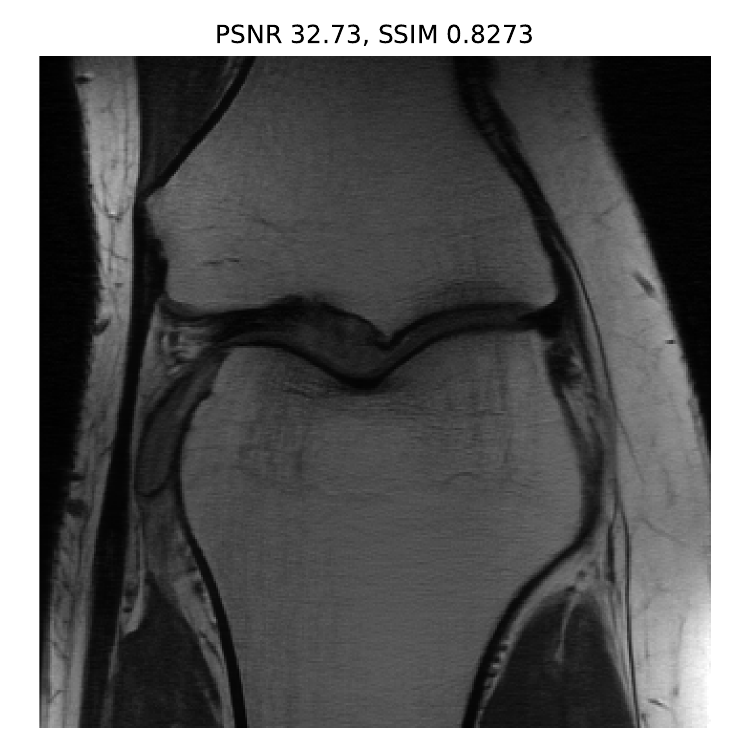}};
\spy on ($(img.center)+(-0.9,-0.75)$)
    in node [anchor=south east] at ($(img.south east)+(-0.05,0.05)$);
\end{tikzpicture}
&
\begin{tikzpicture}[spy using outlines={rectangle, orange, magnification=1.5, size=1.5cm}]
\node (img) {\includegraphics[width=0.21\linewidth, trim=0.8cm 0.5cm 0.8cm 1cm, clip]{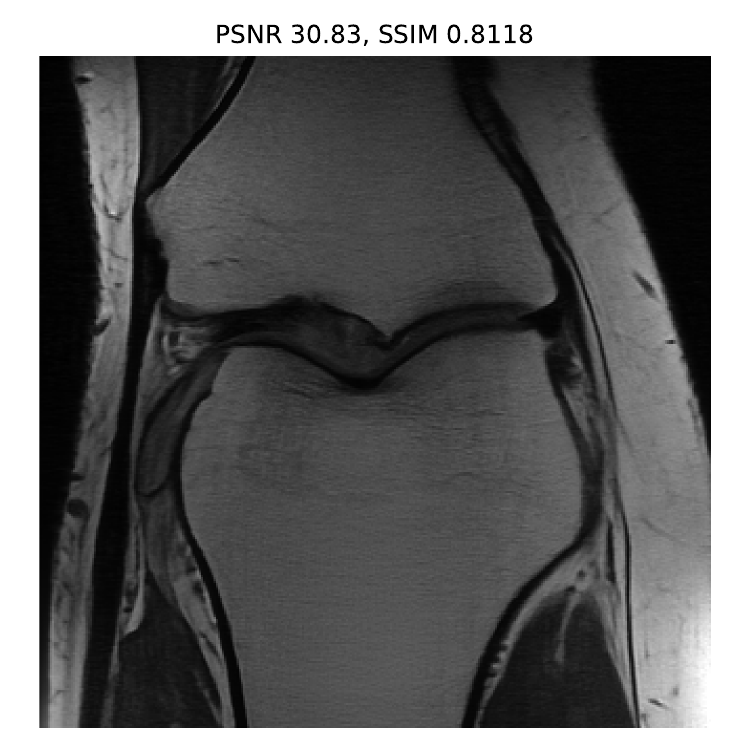}};
\spy on ($(img.center)+(-0.9,-0.75)$)
    in node [anchor=south east] at ($(img.south east)+(-0.05,0.05)$);
\end{tikzpicture}

\\
 Zero-Filled &  MoDL 4 &  MoDL 8 &  MoDL 12  \\
28.17/0.72 & 33.40/0.83 & 32.73/0.83  & 30.83/0.81
\end{tabular}

\vspace{0.2cm}\par\textbf{Test Acceleration: 4}

\begin{tabular}{@{}c@{\hskip 1mm}c@{\hskip 1mm}c@{\hskip 1mm}c@{}}
\begin{tikzpicture}[spy using outlines={rectangle, orange, magnification=1.5, size=1.5cm}]
\node (img) {\includegraphics[width=0.21\linewidth, trim=0.8cm 0.5cm 0.8cm 1cm, clip]{pics/acc/GT.pdf}};
\spy on ($(img.center)+(-0.9,-0.75)$)
    in node [anchor=south east] at ($(img.south east)+(-0.05,0.05)$);
\end{tikzpicture}
&
\begin{tikzpicture}[spy using outlines={rectangle, orange, magnification=1.5, size=1.5cm}]
\node (img) {\includegraphics[width=0.21\linewidth, trim=1cm 0.5cm 1cm 1.5cm, clip]{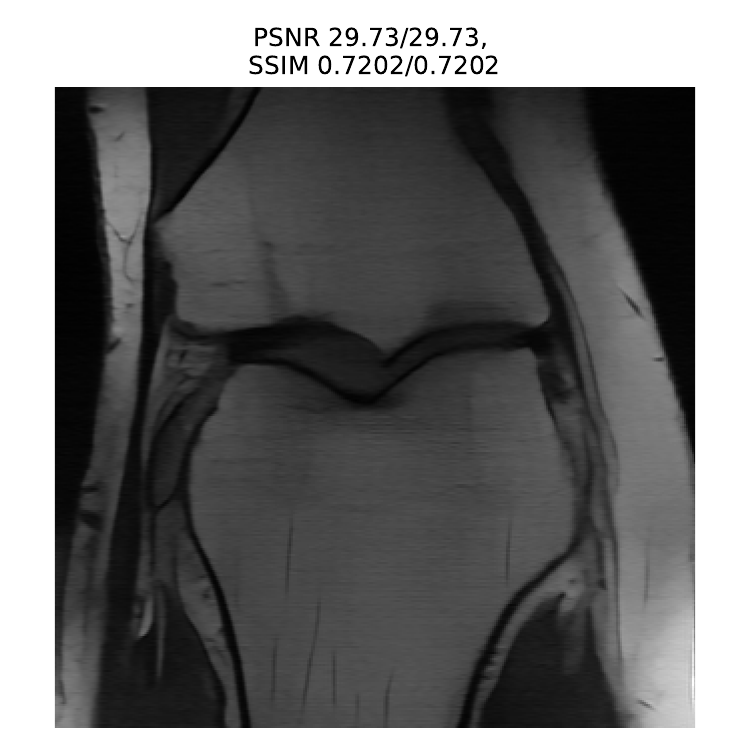}};
\spy on ($(img.center)+(-0.9,-0.75)$)
    in node [anchor=south east] at ($(img.south east)+(-0.05,0.05)$);
\end{tikzpicture}
&
\begin{tikzpicture}[spy using outlines={rectangle, orange, magnification=1.5, size=1.5cm}]
\node (img) {\includegraphics[width=0.21\linewidth, trim=1cm 0.5cm 1cm 1.5cm, clip]{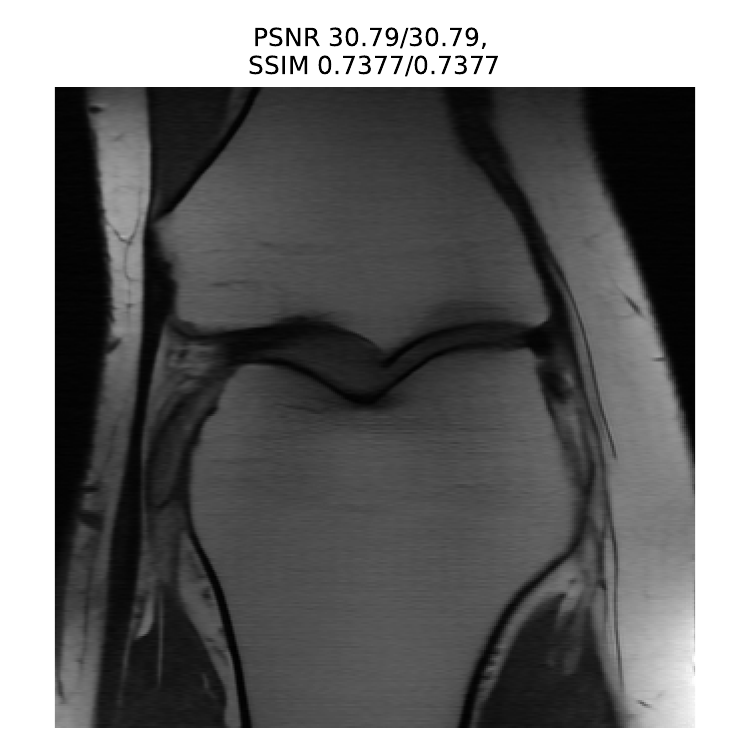}};
\spy on ($(img.center)+(-0.9,-0.75)$)
    in node [anchor=south east] at ($(img.south east)+(-0.05,0.05)$);
\end{tikzpicture}
&
\begin{tikzpicture}[spy using outlines={rectangle, orange, magnification=1.5, size=1.5cm}]
\node (img) {\includegraphics[width=0.21\linewidth, trim=1cm 0.5cm 1cm 1.5cm, clip]{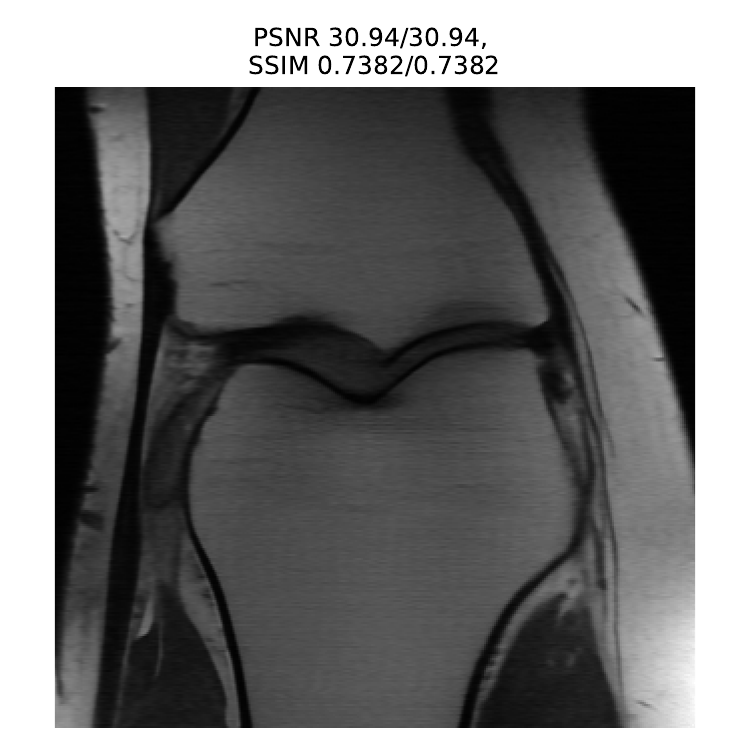}};
\spy on ($(img.center)+(-0.9,-0.75)$)
    in node [anchor=south east] at ($(img.south east)+(-0.05,0.05)$);
\end{tikzpicture}

\\
 Ground Truth &  \warmmethod 4&  \warmmethod 8 &  \warmmethod 12 \\
PSNR/SSIM & 30.61/0.73  & 31.08/0.74 & 30.72/0.73  \\

\begin{tikzpicture}[spy using outlines={rectangle, orange, magnification=1.5, size=1.5cm}]
\node (img) {\includegraphics[width=0.21\linewidth, trim=1.3cm 0.5cm 1.3cm 2cm, clip]{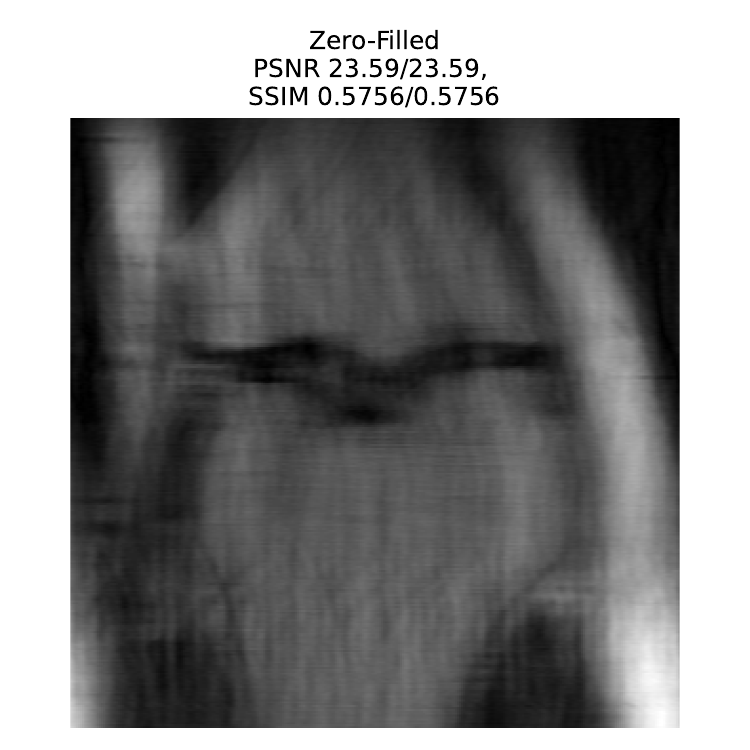}};
\spy on ($(img.center)+(-0.9,-0.75)$)
    in node [anchor=south east] at ($(img.south east)+(-0.05,0.05)$);
\end{tikzpicture}
&
\begin{tikzpicture}[spy using outlines={rectangle, orange, magnification=1.5, size=1.5cm}]
\node (img) {\includegraphics[width=0.21\linewidth, trim=0.8cm 0.5cm 0.8cm 1cm, clip]{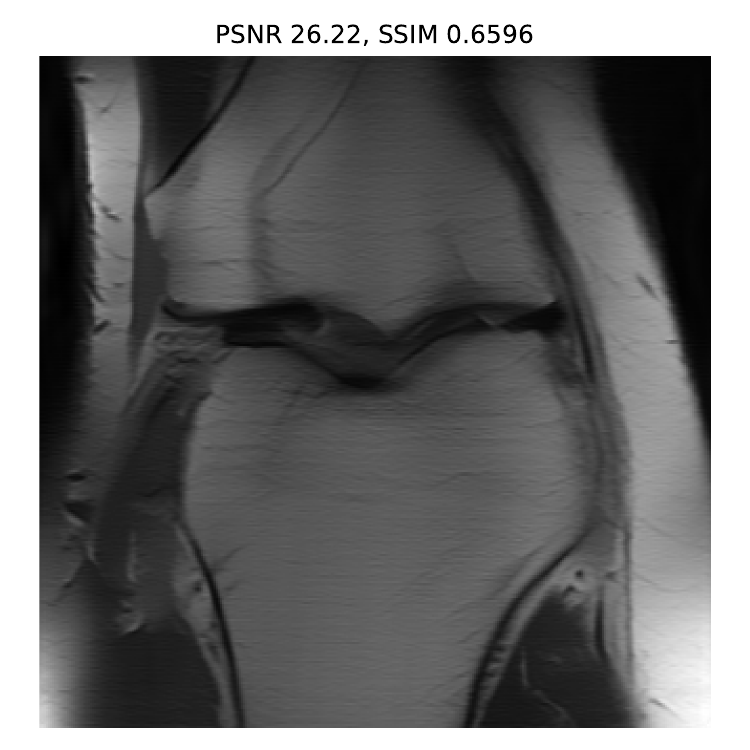}};
\spy on ($(img.center)+(-0.9,-0.75)$)
    in node [anchor=south east] at ($(img.south east)+(-0.05,0.05)$);
\end{tikzpicture}
&
\begin{tikzpicture}[spy using outlines={rectangle, orange, magnification=1.5, size=1.5cm}]
\node (img) {\includegraphics[width=0.21\linewidth, trim=0.8cm 0.5cm 0.8cm 1cm, clip]{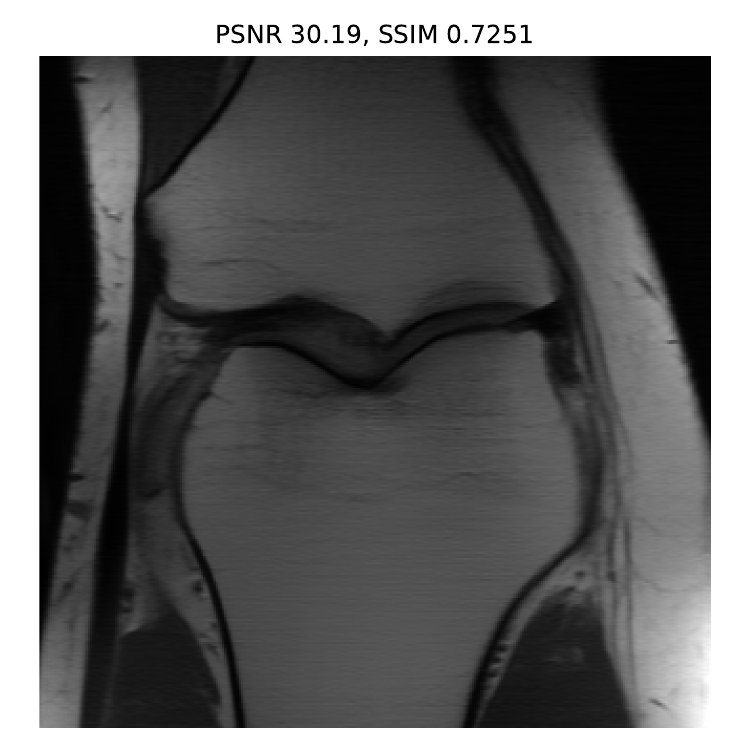}};
\spy on ($(img.center)+(-0.9,-0.75)$)
    in node [anchor=south east] at ($(img.south east)+(-0.05,0.05)$);
\end{tikzpicture}
&
\begin{tikzpicture}[spy using outlines={rectangle, orange, magnification=1.5, size=1.5cm}]
\node (img) {\includegraphics[width=0.21\linewidth, trim=0.8cm 0.5cm 0.8cm 1cm, clip]{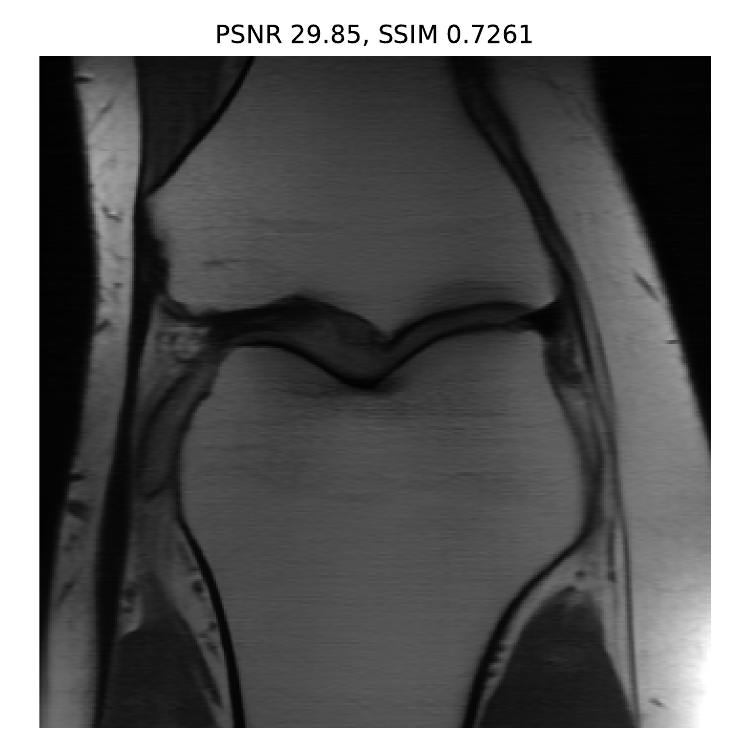}};
\spy on ($(img.center)+(-0.9,-0.75)$)
    in node [anchor=south east] at ($(img.south east)+(-0.05,0.05)$);
\end{tikzpicture}

\\
Zero-Filled &  MoDL 4 &  MoDL 8 &  MoDL 12  \\
23.59/0.58 & 26.22/0.66 & 30.19/0.73  & 29.85/0.73
\end{tabular}
\caption{Compressed sensing MRI reconstruction at an acceleration factor of $\times 4$ and $\times 12$ using \warmmethod and MoDL models trained at different acceleration factors. \warmmethod model achieves the best overall  reconstructions.}
\label{fig:acc_mri_412}
\end{figure}

%% file: tables/table_perf_accelerations.tex
\begin{table*}[htbp]
    \floatconts
    {tab:perf_acc}
    {\caption{Quantitative evaluation of reconstruction performance under acceleration-factor shifts. Each row reports the PSNR/SSIM values obtained when testing at the acceleration factors indicated in the columns, for models trained at the factor specified in the second column or trained generically. \warmmethod consistently achieves the three highest PSNR values across all testing acceleration factors and training configurations. The best, second-best, and third-best values are highlighted in green, orange, and red, respectively.}}
    {
        \centering
        \renewcommand{\arraystretch}{0.9}
        \resizebox{0.7\textwidth}{!}{
        \begin{tabular}{
        l c
        !{\color{black}\vrule width 1.2pt}
        c c c
        }
        \toprule
        \textbf{Method} & \textbf{Training}
        & \textbf{$\times 4$}
        & \textbf{$\times 8$}
        & \textbf{$\times 12$} \\
        \midrule
        Zero-filled & Generic
        & 27.00/0.63 & 24.04/0.50 & 23.28/0.45\\
        \midrule
        DDRM & Generic
        & 29.45/0.70 & 27.90/0.59 & 26.37/0.52\\
        RAM & Generic
        & 29.68/0.72 & 28.07/0.61 & 26.47/0.54\\
        \midrule
        Unrolling & $\times 4$
        & 29.78/0.73 & 26.44/0.59 & 24.55/0.51\\
        Unrolling & $\times 8$
        & 29.40/0.73 & 27.96/0.62 & 26.74/0.55\\
        Unrolling & $\times 12$
        & 28.40/0.72 & 24.04/0.50 & \third{26.92/0.56}\\
        \midrule
        RISP & $\times 4$
        & 29.40/0.68 & 26.74/0.57 & 24.66/0.49\\
        RISP & $\times 8$
        & 29.02/0.64 & 27.94/0.56 & 26.52/0.51\\
        RISP & $\times 12$
        & 28.49/0.62 & 27.43/0.54 & 26.55/0.50\\
        \midrule
        \textbf{\warmmethod} & \textbf{$\times 4$}
        & \textbf{\best{30.08/0.74}}
        & \second{\textbf{28.44/0.63}}
        & \textbf{\third{26.92/0.55}}\\
        \textbf{\warmmethod} & \textbf{$\times 8$}
        & \textbf{\second{30.07/0.74}}
        & \textbf{\best{28.56/0.64}}
        & \textbf{\second{27.25/0.56}}\\
        \textbf{\warmmethod} & \textbf{$\times 12$}
        & \textbf{\third{29.96/0.74}}
        & \textbf{\third{28.42/0.63}}
        & \textbf{\best{27.35/0.57}}\\
        \bottomrule
        \end{tabular}
        }
    }
\end{table*}

%% file: pics/brain/figure_brain.tex
\begin{figure}[htbp]
\centering
\begin{tabular}{@{}c@{\hskip 1mm}c@{\hskip 1mm}c@{\hskip 1mm}c@{}}

\begin{tikzpicture}[spy using outlines={rectangle, orange, magnification=1.5, size=1.5cm}]
\node (img) {\includegraphics[width=0.22\linewidth, trim=0.8cm 0.5cm 0.8cm 1cm, clip]{pics/brain/brain_GT.pdf}};
\spy on ($(img.center)+(-0.3,0.75)$)
    in node [anchor=south east] at ($(img.south east)+(-0.05,0.05)$);
\end{tikzpicture}
&
\begin{tikzpicture}[spy using outlines={rectangle, orange, magnification=1.5, size=1.5cm}]
\node (img) {\includegraphics[width=0.22\linewidth, trim=1.3cm 0.5cm 1.3cm 2cm, clip]{pics/brain/brain_ZF.pdf}};
\spy on ($(img.center)+(-0.3,0.75)$)
    in node [anchor=south east] at ($(img.south east)+(-0.05,0.05)$);
\end{tikzpicture}
&
\begin{tikzpicture}[spy using outlines={rectangle, orange, magnification=1.5, size=1.5cm}]
    \node (img) {
        \includegraphics[
            width=0.22\linewidth,
            trim=1cm 0.5cm 1cm 1.5cm,
            clip
        ]{pics/brain/brain_RAM.pdf}
    };

    \spy on ($(img.center)+(-0.3,0.75)$)
        in node[anchor=south east]
        at ($(img.south east)+(-0.05,0.05)$);
\end{tikzpicture}
&
\begin{tikzpicture}[spy using outlines={rectangle, orange, magnification=1.5, size=1.5cm}]
\node (img) {\includegraphics[width=0.22\linewidth, trim=1cm 0.5cm 1cm 1.5cm, clip]{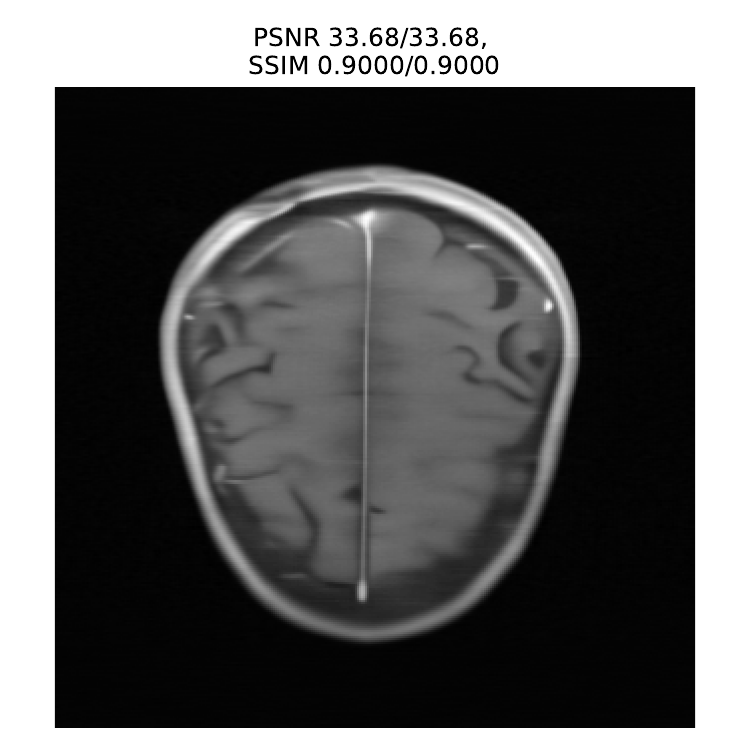}};
\spy on ($(img.center)+(-0.3,0.75)$)
    in node [anchor=south east] at ($(img.south east)+(-0.05,0.05)$);
\end{tikzpicture}

\\
(a) Ground Truth & b Zero-Filled & (c) RAM & (d) RISP k \\
PSNR/SSIM & 25.72/0.74 & 34.46/0.91 & 33.68/0.90 \\

\begin{tikzpicture}[spy using outlines={rectangle, orange, magnification=1.5, size=1.5cm}]
\node (img) {\includegraphics[width=0.22\linewidth, trim=0.9cm 0.5cm 0.9cm 1.3cm,clip]{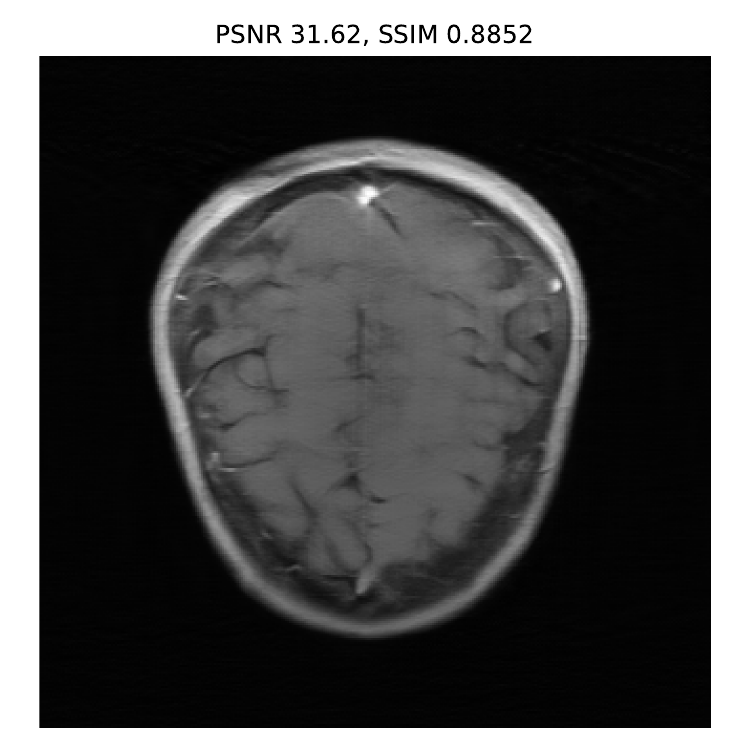}};
\spy on ($(img.center)+(-0.3,0.75)$)
    in node [anchor=south east] at ($(img.south east)+(-0.05,0.05)$);
\end{tikzpicture}
&
\begin{tikzpicture}[spy using outlines={rectangle, orange, magnification=1.5, size=1.5cm}]
\node (img) {\includegraphics[width=0.22\linewidth, trim=0.9cm 0.5cm 0.9cm 1.3cm,clip]{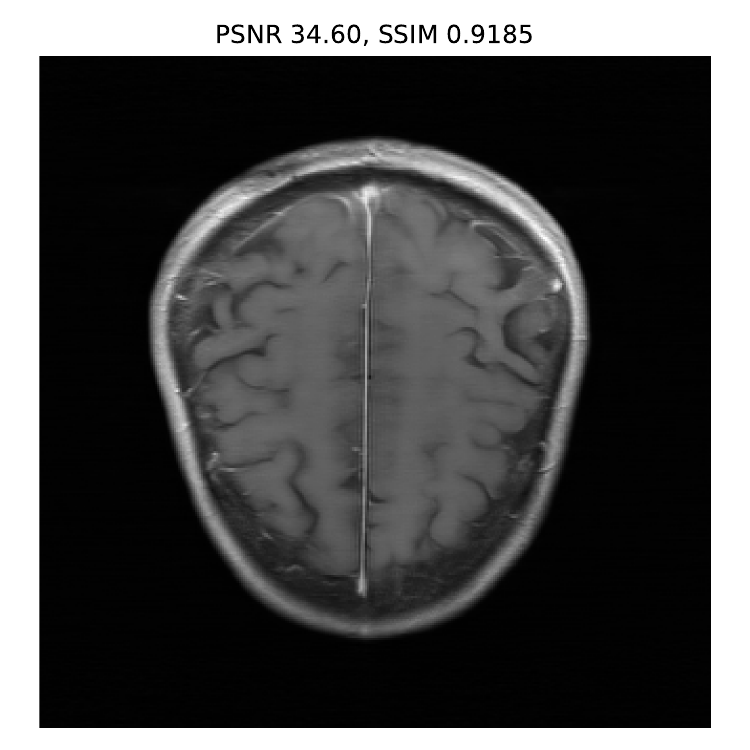}};
\spy on ($(img.center)+(-0.3,0.75)$)
    in node [anchor=south east] at ($(img.south east)+(-0.05,0.05)$);
\end{tikzpicture}
&
\begin{tikzpicture}[spy using outlines={rectangle, orange, magnification=1.5, size=1.5cm}]
\node (img) {\includegraphics[width=0.22\linewidth, trim=1cm 0.5cm 1cm 1.5cm, clip]{pics/brain/brain_RAMiDEQ_knee.pdf}};
\spy on ($(img.center)+(-0.3,0.75)$)
    in node [anchor=south east] at ($(img.south east)+(-0.05,0.05)$);
\end{tikzpicture}
&
\begin{tikzpicture}[spy using outlines={rectangle, orange, magnification=1.5, size=1.5cm}]
\node (img) {\includegraphics[width=0.22\linewidth, trim=1cm 0.5cm 1cm 1.5cm, clip]{pics/brain/brain_RAMiDEQ_brain.pdf}};
\spy on ($(img.center)+(-0.3,0.75)$)
    in node [anchor=south east] at ($(img.south east)+(-0.05,0.05)$);
\end{tikzpicture}

\\
(e) MoDL k & (f) MoDL b & (g) \warmmethod k & (h) \warmmethod b  \\
31.62/0.89 & 34.60/0.92 & 34.44/0.91 & 35.64/0.93
\end{tabular}
\caption{Compressed sensing MRI reconstruction of brain images at an acceleration factor of $\times 8$, using models trained on either knee (k) or fine-tuned on brain (b) images. \warmmethod fine-tuned on brain images achieves the best reconstruction quality, while the knee-trained model also delivers competitive results.}
\label{fig:brain_mri}
\end{figure}

%% file: tables/table_perf_brain.tex
\begin{table*}[htbp]
    \floatconts
    {tab:perf_brain}
    {\caption{Quantitative evaluation of cross-anatomy generalization on brain MRI. Each row reports the PSNR/SSIM values obtained on the brain test set, for models trained on knee or brain images, fine-tuned on brain data, or applied directly without anatomy-specific training (generic methods). The three highest PSNR values are highlighted respectively in green, orange and red.}}
    {
        \centering
        \renewcommand{\arraystretch}{0.9}
        \resizebox{0.5\linewidth}{!}{
        \begin{tabular}{l l c}
        \toprule
        \textbf{Method} & \textbf{Train} & \textbf{Test: Brains} \\
        \midrule
        Zero-filled & Generic & 25.10/0.73 \\
        \midrule
        DDRM & Generic & 32.07/0.88 \\
        RAM & Generic & \third{34.47/0.91} \\
        \midrule
        \multirow{2}{*}{Unrolling}
        & Knees  & 30.61/0.87 \\
        & Brains & 33.51/0.91 \\
        \midrule
        \multirow{2}{*}{RISP}
        & Knees  & 32.93/0.89 \\
        & Brains & 33.03/0.89 \\
        \midrule
        \multirow{3}{*}{\textbf{\warmmethod}}
        & \textbf{Knees} & \textbf{34.39/0.91} \\
        & \textbf{Fine-tune} & \textbf{\second{35.32/0.92}} \\
        & \textbf{Brains} & \textbf{\best{35.46/0.92}} \\
        \bottomrule
        \end{tabular}
        }
    }
\end{table*}

%% file: pics/multi/figures.tex
\begin{figure}[htbp]
\centering
\begin{tabular}{@{}c@{\hskip 1mm}c@{\hskip 1mm}c@{\hskip 1mm}c@{\hskip 1mm}c@{}}

\begin{tikzpicture}[spy using outlines={rectangle, orange, magnification=2, size=1.5cm}]
\node (img) {\includegraphics[width=0.18\linewidth, trim=0.8cm 0.5cm 0.8cm 1cm, clip]{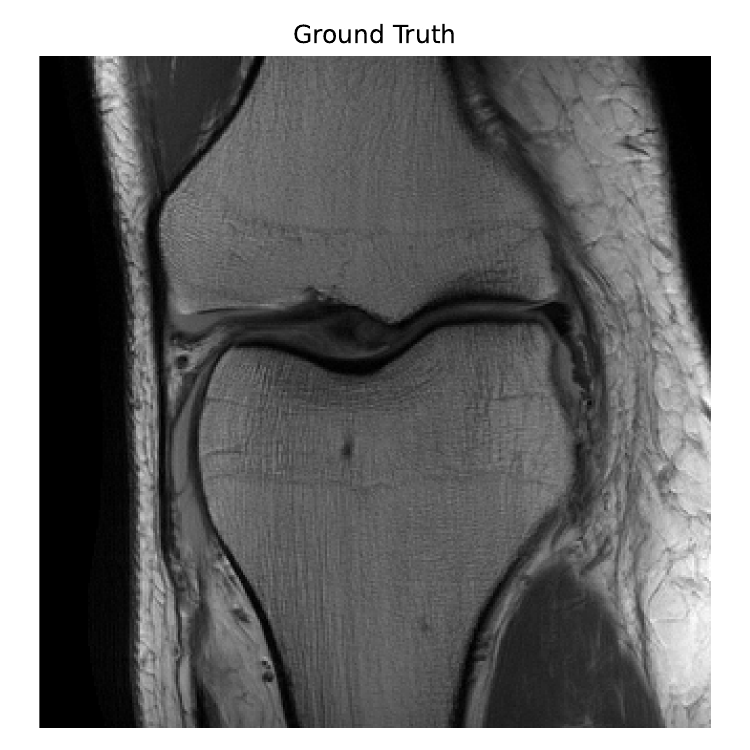}};
\spy on ($(img.center)+(+0.85,0.1)$)
    in node [anchor=south east] at ($(img.south west)+(1.5,0.0)$);
\end{tikzpicture}
&
\begin{tikzpicture}[spy using outlines={rectangle, orange, magnification=2, size=1.5cm}]
\node (img) {\includegraphics[width=0.18\linewidth, trim=1.3cm 0.5cm 1.3cm 2cm, clip]{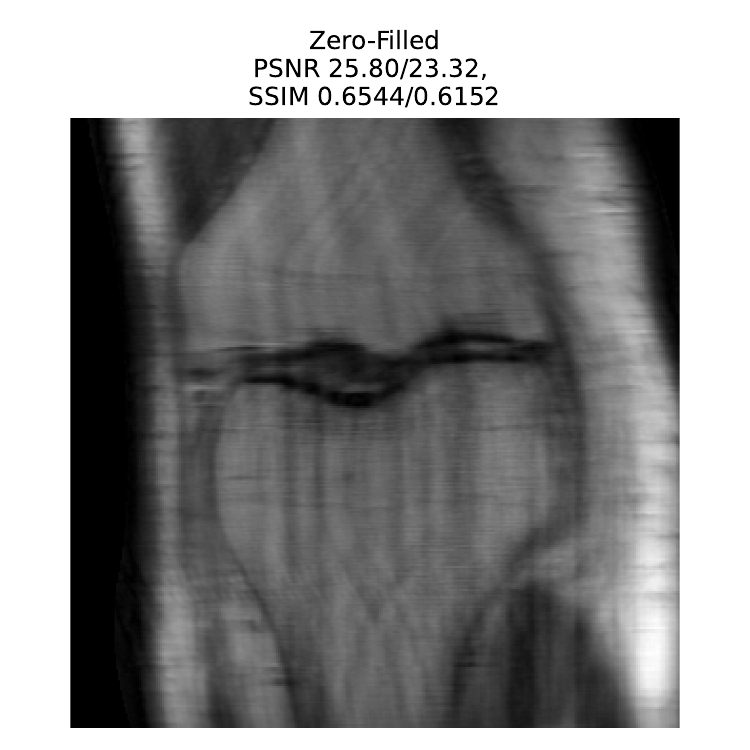}};
\spy on ($(img.center)+(+0.85,0.1)$)
    in node [anchor=south east] at ($(img.south west)+(1.5, 0)$);
\end{tikzpicture}
&
\begin{tikzpicture}[spy using outlines={rectangle, orange, magnification=2, size=1.5cm}]
\node (img) {\includegraphics[width=0.18\linewidth, trim=1cm 0.5cm 1cm 1.5cm, clip]{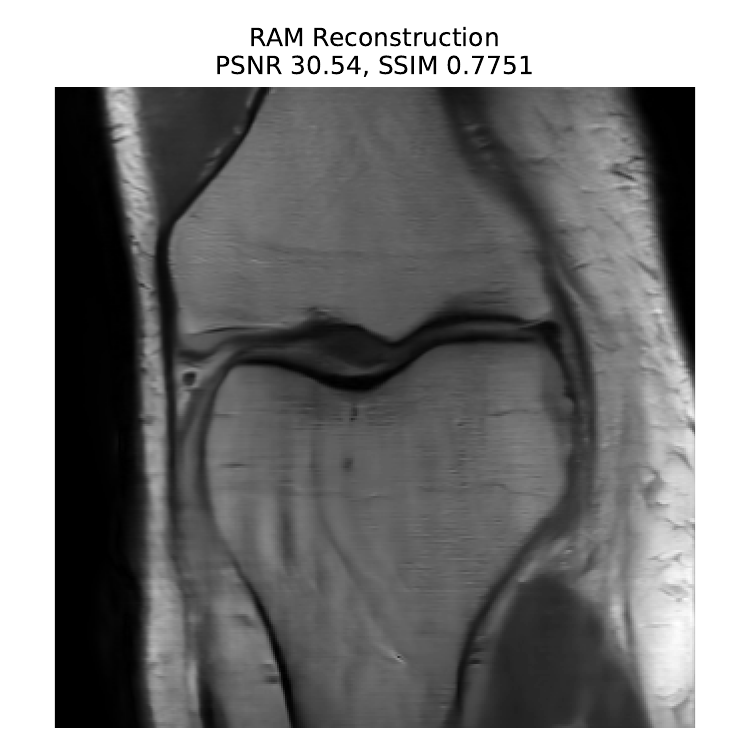}};
\spy on ($(img.center)+(+0.85,0.1)$)
    in node [anchor=south east] at ($(img.south west)+(1.5, 0)$);
\end{tikzpicture}
&
\begin{tikzpicture}[spy using outlines={rectangle, orange, magnification=2, size=1.5cm}]
\node (img) {\includegraphics[width=0.18\linewidth, trim=1cm 0.5cm 1cm 1.5cm, clip]{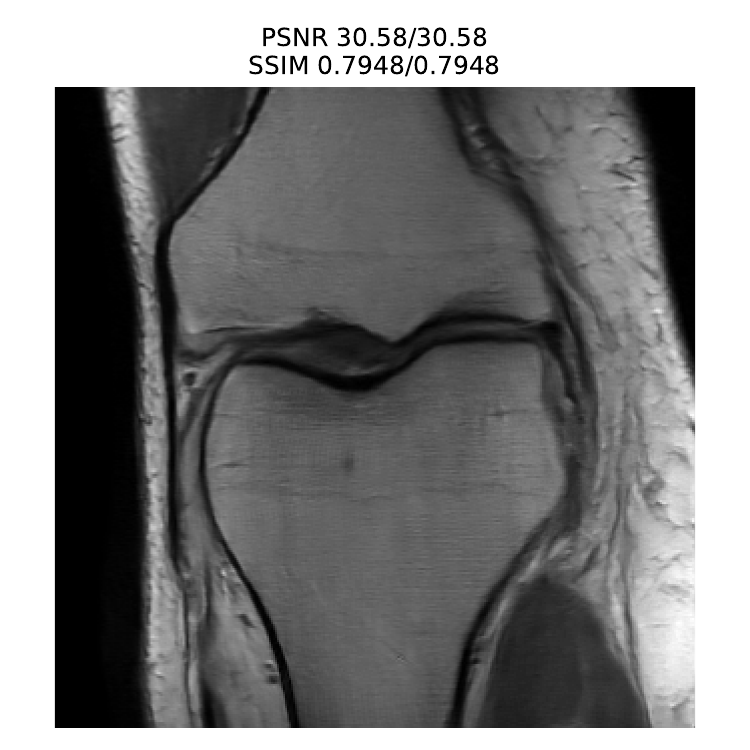}};
\spy on ($(img.center)+(+0.85,0.1)$)
    in node [anchor=south east] at ($(img.south west)+(1.5, 0)$);
\end{tikzpicture}
&
\begin{tikzpicture}[spy using outlines={rectangle, orange, magnification=2, size=1.5cm}]
\node (img) {\includegraphics[width=0.18\linewidth, trim=1cm 0.5cm 1cm 1.5cm, clip]{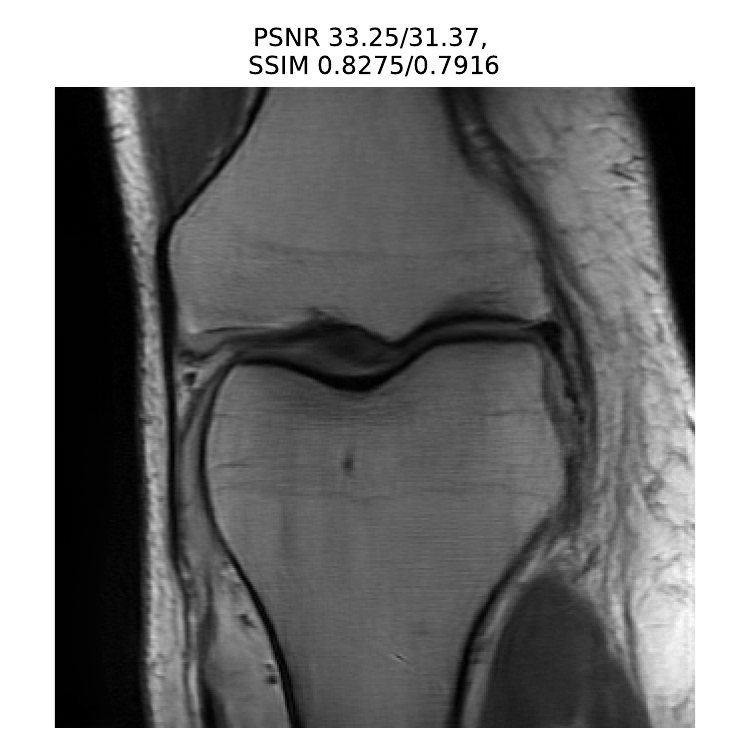}};
\spy on ($(img.center)+(+0.85,0.1)$)
    in node [anchor=south east] at ($(img.south west)+(1.5, 0)$);
\end{tikzpicture}
\\
(a) Ground Truth & (b) Zero-filled & (c) RAM & (d) MoDL & (e) \warmmethod \\
PSNR/SSIM & 25.80/0.65 & 30.54/0.78 & 32.58/0.83 & 33.25/0.83 \\
\end{tabular}
\caption{$\times 8$ Compressed sensing MRI reconstruction with an using various iterative methods. \warmmethod better preserve fine structural details than competing methods.
}
\label{fig:results_multimri}
\end{figure}

%% file: tables/multi_changes.tex
\centering
\renewcommand{\arraystretch}{0.9}
\resizebox{\linewidth}{!}{
\begin{tabular}{cc|cccc}
\hline
\textbf{Anat.} & \textbf{Acc.} & Adjoint & \textbf{RAM} & \textbf{MoDL} & \textbf{\warmmethod} \\
\hline
knee & 4  & 30.53/0.75 & 34.37/0.83 & 34.99/0.86 & \textbf{36.62/0.88} \\
\hline
knee & 12 & 27.98/0.67 & 29.79/0.71 & 31.31/0.76 & \textbf{32.15/0.76} \\
\hline
brain & 8 & 27.72/0.78 & 32.39/0.86 & 32.87/0.88 & \textbf{35.33/0.88} \\
\hline
\end{tabular}
}